\documentclass{amsart}
\usepackage{wasysym}
\usepackage{amsmath}
\usepackage{mathrsfs}
\usepackage{amssymb}
\usepackage{amsthm}
\usepackage{tikz}
\usepackage{float}
\usepackage{enumitem} 
\usepackage{hyperref} 
\usepackage{pdflscape} 

\usepackage[normalem]{ulem}

\usetikzlibrary{matrix,arrows,backgrounds,shapes.misc,shapes.geometric,patterns,calc,positioning}
\usetikzlibrary{calc,shapes}
\usepackage{wrapfig}
\usepackage{epsfig}  
\usepackage[margin=1.3in]{geometry}
\usepackage{color} %
\input{xy}
\xyoption{poly}
\xyoption{2cell}
\xyoption{all}
\newtheorem{thm}{Theorem}[section]
\newtheorem*{thm-non}{Theorem}
\newtheorem{prop}[thm]{Proposition}
\newtheorem{lemma}[thm]{Lemma}
\newtheorem{corollary}[thm]{Corollary}

\theoremstyle{definition}
\newtheorem{defn}[thm]{Definition}

\theoremstyle{remark}
\newtheorem{remark}[thm]{Remark}
\newtheorem{example}[thm]{Example}
\usepackage{graphicx} 

\newcommand{\cris}{\color{blue}}

\newcommand{\cS}{\mathcal{S}}

\newcommand{\cA}{\mathcal{A}}
\newcommand{\cP}{\mathcal{P}}

\newcommand{\ZZ}{\mathbb{Z}}

\newcommand{\rk}{\mathrm{rk}}

\title[Weighted Tait graph models for knot invariants and cluster $F$-polynomials]{Weighted Tait graph models for the Alexander, the Jones, and the cluster $F$-polynomial}
\author{Cristina Ana-Maria  Anghel, Karin Baur, Ralf Schiffler}
\date{\today}

\begin{document}
\maketitle

\begin{abstract}
We develop new models for the Jones and Alexander polynomials via a common combinatorial viewpoint based on weighted lattices on Tait graphs. 
 We express the Alexander polynomial as a weighted sum over all spanning trees of the Tait graph and the Jones polynomial as a weighted sum over all spanning subgraphs of the Tait graph. 

For the Alexander polynomial, our result generalizes a well-known formula obtained by Crowell in 1959 from alternating links to general links. Our approach uses the recently developed connection between knot theory and cluster algebras of Bazier-Matte and the third author, which realizes the Alexander polynomial as specializations of $F$-polynomials and dimension vectors of so-called state modules in the cluster algebra setting. 
There is an open problem to understand the Jones polynomial from this cluster perspective. 

We also obtain new formulas for these $F$-polynomials. We construct a weighted lattice structure on the set of spanning trees of the Tait graph by introducing weights on the angles of the graph. This leads to a geometrical model for the associated state modules and identifies their dimension vectors  as flow vectors on the spanning trees. This is a new combinatorial model for the $F$-polynomial based on the Tait graph, without relying on the underlying cluster algebra construction. The cluster algebra model for the Alexander invariant is then translated lattice-wise by introducing a twisted version of the angle weights. 
A crucial ingredient is the relation between Kauffman's  state models for the Alexander and Jones polynomials. We show that the Kauffman-Alexander states of a link are in bijection with the connected Kauffman-Jones states. 

In Crowell's formula, the Alexander polynomial was realized as a weighted sum over oriented rooted spanning trees of an oriented graph obtained from the link diagram. We introduce an order relation on this set of spanning trees and show that it produces a lattice structure. We show that this lattice is isomorphic to the lattice of spanning trees of the Tait graph. 

Finally, we realize the Jones polynomial as a weighted sum over all spanning subgraphs of the Tait graph, where the weights are associated to the edges of the graph. Each edge has weight 1 or -1 depending on the positive smoothing at the corresponding crossing point. This formula  is different from Twistlethwaite's spanning tree expansion for the Jones polynomial.



\end{abstract}

%
\section{Introduction}

\subsection{Background}
The Alexander polynomial was introduced by Alexander in 1928 \cite{Alexander} in a beautiful paper that contained a combinatorial as well as a homological definition, proved skein relations, and invariance under Reidemeister moves. Over the last 100 years, the Alexander polynomial has been studied by many authors, let us mention Crowell \cite{Crowell59}, Fox \cite{Fox}, Murasugi \cite{Murasugi58}, Kauffman \cite{K83}, Ozsv\'ath and Szab\'o, \cite{OS04-1,OS04-2}, and Rasmussen \cite{Ras03}. In the last five years, a connection to cluster algebras was developed by Bazier-Matte and the third author \cite{BMS1,BMS2}, see also \cite{MMSBV24,CIFLM26}. In particular, it realizes the Alexander polynomial of an arbitrary (prime, curl-free) link diagram as the specialization of (a cluster of) elements in the associated cluster algebra. Still today, the Alexander polynomial bears some secrets. Let us mention Fox's trapezoidal conjecture \cite{Foxconjecture}, which is solved only for special classes of alternating links, see \cite{AJK24,MSBV25}. On the other hand, the Jones polynomial was discovered by Jones in 1987 \cite{Jones87} while working on traces of braid group representations in Hecke algebras. Shortly thereafter, Kauffman gave his famous state model for the Jones polynomial in \cite{K87-state}. Using Tutte's work on graphs, Thistlethwaite obtained  a different formula for the Jones polynomial of an alternating link as a sum over all spanning trees of the Tait graph \cite{T87}. The Jones polynomial is related to Chern-Simons theory \cite{Witten89}, the hyperbolic volume conjecture \cite{Kashaev97}, and Khovanov homology \cite{Kho2000}. A famous open problem is whether the Jones polynomial detects the unknot.  In this context, let us mention the recent breakthrough \cite{BBB} which solves the longstanding open problem that the Burau representation is faithful for $n=4$, and thereby also eliminates a strategy proposed to disprove that the Jones polynomial detects the unknot \cite{Bigelow}. 

In the 1980s, Kauffman gave his celebrated state sum formulas for the Alexander polynomial and for the Jones polynomial \cite{K83,K87-state}. Both formulas are summations over certain states in a model derived from the link diagram. However, the model for the Alexander polynomial is very different from the model for the Jones polynomial. For the Alexander polynomial, a state depends on a chosen segment $a$ of the link diagram. The state consists of a set of markers, each pairing a crossing point to one of its adjacent regions, such that each crossing point and each region (except the two regions at segment $a$) have exactly one marker. The  number of states is not a function of the number of crossing points. 
For the Jones polynomial, the states are obtained by choosing one of two ways of smoothing the diagram at each crossing point. Thus the total number of states is always $2^n$, where $n$ is the number of crossing points. Moreover, each state consists of a set of non-crossing circles in the plane. When the setting is clear from the context, each of these constructions is commonly referred to as Kauffman states. In this paper however, it will be important to distinguish between the two models, and therefore we shall use the terminology \emph{Kauffman-Alexander states} and \emph{Kauffman-Jones states}.

\subsection{Main results}
While the Alexander polynomial was proved to come from $F$-polynomials, there is an open problem to understand the Jones polynomial of an arbitrary link from this cluster perspective. This is only known in the special case of 2-bridge links \cite{LS}.
We will show that the $F$-polynomial model for the Alexander invariant can be translated lattice-wise using a new definition of weights on the Tait graph, called ``angle weights''. Then, we show that the Tait graph can be used via different weights, which we call ``edge weights'' in order to obtain the Jones polynomial. This opens up a direction towards a new intersection point between the theory of cluster algebras via $F$-polynomials and the Jones invariant. Along the way we will show an extension of Crowell's famous model for alternating links to a model for any link via twisted angle weights on the Tait graph. 
 A summary of our results is as follows:
\begin{itemize}[leftmargin=0.3 in]
    \item  Geometric and combinatorial models for the $F$-polynomial and the state module $M(\cS)$ via connected Kauffman-Jones states (Theorem \ref{thm intro 5.4}, Corollary \ref{ref intro cor}) and via angle weights on the Tait graph (Theorem \ref{thm intro 6.6})
    \item New weighted partial orders that produce lattice structures on spanning trees of the Tait graph via twisted angle weights (Subsection \ref{subsect 71}) and on oriented rooted trees on the Crowell graph via inosculation pairs (Subsection \ref{ss: poset Crowell})
    \item Weighted lattice correspondence between the Tait lattice and  the Crowell lattice (Theorem \ref{thm identif})
    \item  Extension (from alternating to arbitrary links) of Crowell's formula for the Alexander polynomial as a weighted sum over oriented rooted spanning trees of the Tait graph
     (Theorem \ref{thm intro 7.1}).
\item  A new formula for the Jones polynomial as a weighted sum over all spanning subgraphs of the Tait graph.(Theorem \ref{thm intro 8.5}).
\end{itemize}

\subsection{Kauffman-Alexander states and connected Kauffman-Jones states}

Our first result is an explicit bijection $\varphi_a$ from Kauffman-Alexander states to connected Kauffman-Jones states.  The map is defined by smoothing every crossing point in such a way that the region that contains the marker gets connected to the region across from it. 
 
\begin{thm}\label{thm intro 3.1} (Theorem~\ref{thm:bijection}) Let $D$ be a diagram of an oriented link and let $a$ be a segment of $D$. The map $\varphi_a$ is a bijection from Kauffman-Alexander states (relative to $a$) to connected Kauffman-Jones states. 
\end{thm}

\subsection{Geometric model for the $F$-polynomial via connected Kauffman-Jones states}
We turn our attention towards an intersection point between knot theory, cluster algebras and representation theory of quivers. In \cite{BMS1,BMS2}, starting from a link diagram $D$, the authors define a quiver $Q$  whose vertices are the segments of $D$ and with arrows going clockwise around the crossing points.
The representations of this quiver and the corresponding generators of the cluster algebra carry information about the link. For a choice of  a segment $a$ using the quiver $Q$ one constructs a module $T(a)$ called the ``link diagram module''.
Then, the $F$-polynomial associated to this module is given by a sum over all submodules $L$ of $T(a)$: $$F_{T(a)}=\sum_{L\subset T(a)} \mathbf{y}^{\underline{\dim}\, L},$$ where ${\underline{\dim}\, L}$ is the dimension vector of $L$. In \cite[Theorem 1.2]{BMS1} it is shown that the submodule lattice of $T(a)$
is isomorphic to the lattice of Kauffman states relative to segment $a$. Furthermore, in \cite[Theorem 1.1]{BMS1} the Alexander polynomial of $L$ is realized as a specialization of the $F$-polynomial. In particular, there is a bijection between Kauffman-Alexander states $\cS$ relative to $a$ and submodules $M(\cS)$ of the link diagram module $T(a)$. We call the modules $M(\cS)$ \emph{state modules}. Under this, the minimal state corresponds to the zero module and the maximal state corresponds to $T(a)$. Using our bijection $\varphi_a$ of Theorem~\ref{thm intro 3.1}, we can reinterpret the formula above in terms of connected Kauffman-Jones states $\varphi_a(\cS)$.

In Definition \ref{def:flow} we introduce the notion of a flow vector $\mathbf{d}(\sigma)$ associated to a connected Kauffman-Jones state $\sigma$ defined via
 the geometry of the state $\varphi_a(\cS)$. We will see that the flow vector recovers the dimension vector of the corresponding state module $M(\cS)$.
With these tools we obtain a geometric description of the module $M(\cS)$ and prove that it is encoded by the flow vectors.
\begin{thm}\label{thm intro 5.4} (Theorem \ref{thm:KJ-state-gives-module})
The Kauffman-Jones circle $\sigma=\varphi_a(\cS)$ together with the minimal state markers completely determines the module $M(\cS)$ of the Kauffman-Alexander state $\cS$. 
In particular, 
the flow vector $\mathbf{d}(\sigma)$ of $\sigma$, 
is the dimension vector of the state module $M(\cS)$. 
\end{thm}

As an application we obtain the following corollary.

\begin{corollary}\label{ref intro cor} For every segment $a$ of the link diagram, the $F$-polynomial of the link diagram module $T(a)$ is given by
\[F_{T(a)} =\sum_{\sigma=\varphi_a(\cS)} \mathbf{y}^{\mathbf{d}(\sigma)},\] 
where the sum is over all connected Kauffman-Jones states $\sigma$ and  $\mathbf{d}(\sigma)$ is the flow vector of $\sigma$. 
\end{corollary}

This provides a purely geometrical interpretation of the $F$-polynomial (constructed via flow vectors along Kauffman states) whose construction a priori originates in cluster algebras and representations of quivers. It opens up a new way of studying these polynomials and their relation to knot theory. 
\subsection{Combinatorial model for the $F$-polynomial via angle weights on the Tait graph} 
On the other hand, we explain how the Kauffman-Alexander states (and hence the connected Kauffman-Jones states) correspond to the spanning trees of the Tait graph of the  link diagram. This is already stated as a remark in Kauffman's book \cite{K83}, and we include a proof for convenience. 
As a corollary, we obtain that the determinant of an alternating link is equal to the number of spanning trees of the Tait graph in Corollary~\ref{cor determinant}.

Motivated by this property we pass to combinatorial
tools and provide the following combinatorial model for the $F$-polynomial. 

For prime links, Kauffman introduced an order relation under which the Kauffman-Alexander states relative to segment $a$ form a distributive lattice. He gave an explicit construction of the unique minimal and the unique maximal state. This leads to a poset of Kauffman-Alexander states  $\cA_a^D$ which are 
weighted with Kauffman weights denoted by $w_K$.

In Theorem~\ref{thm:spanningtree} we give an algorithm to construct the spanning tree corresponding to the minimal Kauffman-Alexander state relative to segment $a$. It is given by the depth-first-search algorithm in the Tait graph, taking the shaded region (in a checkerboard coloring of the link diagram) at segment $a$ as the root, and the initial edge is determined by the unshaded region at $a$. 

Inspired by the flow vector on connected Kauffman-Jones states, we also define an \emph{angle weight} on the Tait graph. Let us  denote by $St(G)$ the set of spanning trees of the Tait graph $G$. Here an \emph{angle} is a pair consisting of a vertex and an adjacent region in the graph. For every spanning tree $H \in St(G)$, the comparison with the minimal spanning tree produces a weight $w_a(H)$ by adding up the angle weights of all vertices.  
With this weight function, we realize the $F$-polynomial as follows. 

\begin{thm}\label{thm intro 6.6} (Theorem \ref{thm Fpolytree})
For every segment $a$, the $F$-polynomial of the module $T(a)$ is equal to 
\[ F_{T(a)} = \sum_H w_a(H),\]
where the sum is over all spanning trees of the Tait graph.
\end{thm}
This result shows a new intersection point between the theory of cluster algebras and the combinatorics of the Tait graph. More specifically we arrive at a purely combinatorial model for the F-polynomial, which a priori comes from cluster algebras and here is described directly via the weighted spanning trees of the Tait graph. We plan to investigate this further in the future.
%
\subsection{The Alexander polynomial via spanning trees of the Tait graph}

Almost 70 years ago, Crowell \cite{Crowell59} proved that the Alexander polynomial of an \emph{alternating} link is given by a weighted sum over all oriented spanning trees in the Crowell graph. 
We obtain a generalized weighted formula for \emph{arbitrary} links, as follows. 

Instead of Crowell's graph, we use the Tait graph $G$ of possibly non-alternating links. We shall see in Corollary~\ref{cor crowell} that our construction is equivalent to Crowell's for alternating links. Guided by the definition of the angle weight and the flow that we defined in order to obtain the $F$-polynomial, we introduce a new pair of weights. More precisely for a tree $H \in St(G)$, we construct combinatorially the \emph{twisted weights} $(l(H), w_{a,\mathbb{Z}}(H))$, where:
\begin{itemize}
\item $w_{a,\mathbb{Z}}(H)$ is the so-called \emph{integral angle weight of $H$} 
    \item $l(H)$ is the \emph{sign weight of our tree}, as in Definition \ref{def integral angle weight}.
\end{itemize}
This weighted structure on the set of trees in the Tait graph leads to the following model.
\begin{thm}\label{thm intro 7.1} (Theorem \ref{thm:alexander-poly}) Let $L$ be an oriented prime link with diagram $D$. For every segment $a$ of $D$, the Alexander polynomial 
 of $L$ is
\[\Delta_L(t)=\sum_{H \in St(G)}  (-1)^{l(H)} (-t)^{w_{a,\mathbb{Z}}(H)}.
\]
\end{thm}

\subsection{New poset structure on spanning trees of the Tait graph -- inosculation pairs}
Now we investigate the case of an alternating link diagram $D$. In this case, Crowell defines an oriented graph $\vec{D}$ whose vertices are the crossing points of the diagram and whose arrows are the segments of $D$ 
oriented towards the undercrossings. 
We denote by $Tr(x)$ the set of all oriented rooted spanning trees of $\vec{D}$ with root $x$. 
Crowell assigns to every tree $T \in Tr(x)$ a weight which we call the ``Crowell weight'' $w_C(T)$. He proceeds to show that the Alexander polynomial of an alternating link $L$ can be computed via this weighted poset \cite[Theorem 2.12]{Crowell59}. This model does not have an extension to non-alternating links.

In~\cite{Durusoy13}, Durusov constructs a covering relation on the set $Tr(x)$ of Crowell trees called ``terminal edge exchange'' and proves that the resulting poset is not a lattice. 
This holds even for  reduced alternating diagrams of prime alternating knots. As a consequence, under the construction of ~\cite{Durusoy13}, there is no direct correspondence between Kauﬀman states and Crowell trees  
as the former form a lattice while the latter, in general, do not. 

In subsection \ref{ss: poset Crowell}, we address this problem by introducing a refined order on the structure on Crowell's tree model by considering pairs formed by a rooted spanning tree together with a dual corooted spanning tree. We call these pairs \emph{inosculation pairs} after the natural inosculation phenomenon in which trunks, branches or roots of two trees grow together. With this refined order we prove that we do obtain a lattice structure on $Tr(x)$, thereby solving  
the problem raised by Durusoy.

Let us recall that to describe the Alexander polynomial of a general link we used its Tait graph with the twisted angle weights $(St(G), \left(l,w_{a,\mathbb{Z}})\right)$.
We show that for an alternating diagram we have the property that the sign weight is constantly zero. As a consequence, the Alexander polynomial in this case is given by the set of integral angle weights $(St(G), \left(l,w_{a,\mathbb{Z}})\right)$.

Overall, with the above definitions, for any {\em alternating} link diagram we have three posets:
\begin{itemize}
\item Poset of spanning trees of the Tait graph with the integral angle weights $(St(G), w_{a,\mathbb{Z}})$ 
\item Poset of Kauffman-Alexander states with the Kauffman weights $(\cA_a^D, w_K)$
\item Poset of spanning trees of Crowell graph with the Crowell weights $(Tr(x),w_C)$.
\end{itemize}

We construct explicit maps between these three posets and prove that they lead to weighted isomorphisms of lattices.

\begin{thm}\label{thm identif} (Theorem \ref{thm identif weight a} and Theorem \ref{thm identifweight})
For any alternating link diagram $D$, the weighted poset of spanning trees of the Tait graph $G$ with 
integral angle weights is isomorphic to the weighted poset of Kauffman-Alexander states with  Kauffman weights which in turn is isomorphic to the weighted poset of spanning trees of the Crowell graph with  Crowell weights that we defined above:
\begin{equation*}
\xymatrix@C50pt{ (St(G),  w_{a,\mathbb{Z}}) \ar[r]^{\psi_a^{-1} }_{\cong}& (\cA_a^D, w_K)\ar[r]^{\chi_a \circ \varphi_a}_{\cong} &
 (Tr(x),w_C)}
\end{equation*}
\end{thm}

\subsection{The Tait graph model extends Crowell's model for non-alternating links}

 Let us look at the associated state models for the Alexander polynomial in the above context provided by an alternating link. In  Theorem \ref{thm intro 7.1} we use the poset of spanning trees of the Tait graph together with the twisted angle weights $(St(G), \left(l,w_{a,\mathbb{Z}})\right)$. On the other hand, for an alternating link diagram the sign weight function $l$ is constantly zero. 

So we have the following models for the Alexander polynomial, defined via
\begin{itemize}
    \item the poset of spanning trees of the Tait graph with the integer angle weights $(St(G), w_{a,\mathbb{Z}})$ (following from Theorem \ref{thm intro 7.1})
    \item the  poset of spanning trees of Crowell graph with the Crowell's weight $(Tr(x),w_C)$.
\end{itemize}
 We conclude that for alternating links our model and Crowell's model correspond to each other term-wise.
\begin{corollary}\label{thm:alexander-poly-altern'}(Theorem \ref{thm:alexander-poly-altern'})
Let $L$ be an oriented alternating link with diagram $D$. For every segment $a$ of $D$, our model for the Alexander polynomial via angle weights on the Tait graph $G$ 
(Theorem \ref{thm intro 7.1}) corresponds term-wise to the Crowell model for the Alexander polynomial via the identification of the weight lattices that parametrise these two models (Theorem \ref{thm identif}): 
\[\Delta_L(t)=\sum_{H \in St(G)} (-t)^{w_{a,\mathbb{Z}}(H)} \quad\longleftrightarrow
\quad\Delta_L(t)=\sum_{T\in Tr(x)} w_C(T)
\]
where the sum is over all spanning trees $H$ of the Tait graph.
\end{corollary}
As we discussed in the definition of Crowell's model, its combinatorics uses in an essential manner the property of the alternating diagram $D$ in order to obtain its Crowell oriented graph $\vec{D}$.
This method does not produce a well-defined oriented graph if $D$ is non-alternating. The advantage of considering the Tait graph instead is that it is defined for any diagram and the new notion that we introduce, namely the ``twisted angle weights'', allows us to provide an extension of Crowell's coefficients to a general link situation. 

\begin{corollary} \label{cor crowell}Let $L$ be an oriented prime link. Then the combinatorial model for the Alexander polynomial from Theorem \ref{thm intro 7.1}: \[\Delta_L(t)=\sum_{H \in St(G)} (-1)^{l(H)} (-t)^{w_{a,\mathbb{Z}}(H)}
\] defined via twisted angle weights on the Tait graph is an extension of Crowell's model. 
\end{corollary}

\subsection{The Jones polynomial via edge weights on the Tait graph}
 In 1987, Thistlethwaite obtained a formula for the Jones polynomial as a sum over all spanning trees of the Tait graph \cite{T87}. This formula was inspired by the Tutte polynomial of graphs. The weights are given by internal and external activity of the edges. It is curious that we use the same parametrizing set above in our formula for the Alexander polynomial but  work with 
angle weights. 

Here we present a different formula for the Jones polynomial in terms of the Tait graph by consider spanning subgraphs instead of spanning trees. Thus our parametrizing set is different from the one used by Thistlethaite.

Our motivation is to understand these two knot invariants: the Alexander polynomial and the Jones polynomial from common perspectives.  It is then natural to study the contribution of the connected Kauffman-Jones states (that encode the Alexander polynomial) to the Jones polynomial or the Kauffman bracket. Recall that the \emph{determinant} $\det L$ of  a link $L$ is defined as the evaluation of the Alexander polynomial at $t=-1$. 

\begin{thm}\label{thm intro 4.1} (Theorem \ref{thm b})
For any alternating link diagram $D$, the restriction of the Kauffman bracket to the connected  Kauffman-Jones states is 
equal to $\det(L)\cdot A^{b}
$, for some integer $b$. 
\end{thm}

We are going to explicitly compute this contribution as follows. A \emph{spanning subgraph} of $G$ is a subgraph that has the same vertex set as $G$. The weight function on a spanning subgraph is now given by defining a weight on the edges of $G$.
Recall that the edges of the Tait graph $G$ are the crossing points of the link diagram. 
We define the \emph{edge weight} $\varpi(x)$ of $x$ in $G$ as 
\[ \varpi(x)=\left\{\begin{array}{ll} +1 &\textup{if the positive smoothing of the crossing point $x$ in $D$ joins two shaded regions};\\ -1&\textup{otherwise.} 
\end{array}\right.\]
The edge weight $\varpi(H)$ of a subgraph $H$ is then simply defined as the sum of the weights of its edges. Let $k(H):=\rk\, \pi_0(H) + \rk\,\pi_1(H)-1$. 
Note that $\rk\, \pi_0(H)$ is the number of connected components of $H$ and $\rk\,\pi_1(H)$ is the number of chordless cycles in $H$. 

To abbreviate notation we write ${\rm sp}(G)$ for the set of spanning subgraphs of $G$.
 With these definitions, we can express the Jones polynomial of a link via edge weights on the spanning subgraphs of the Tait graph, as follows.
\begin{thm}\label{thm intro 8.5}(Theorem \ref{thm:jones-poly})
Let $L$ be a link with diagram $D$. 
Its Jones polynomial is equal to 
\[
 J_L(t)= 
(-1)^{\textup{Wr}(D)} \,t^{(\varpi(G) +3 \textup{Wr}(D))/4}
\sum_{ H\in{\rm sp}( G)}  t^{-\varpi(H)/2} (-t^{-1/2}-t^{1/2})^{k(H)}.
\]
Here $\textup{Wr}(D)$ is the writhe of the diagram $D$.
\end{thm}

\begin{corollary} The restriction of the Kauffman bracket to the connected  Kauffman-Jones states, encoded by the constant $b$ as in Theorem~\ref{thm intro 4.1}, is (up to sign) equal to the difference of the number of shaded regions and the number of unshaded regions in the checkerboard coloring of the link diagram. 
\end{corollary}

\subsection{Organisation of the paper}
The paper is organized as follows. After a brief preliminary section, we prove Theorem~\ref{thm intro 3.1} in Section~\ref{sect 3}. The contribution of connected Kauffman-Alexander states is studied in Section~\ref{sec:kauffman-bracket}. In Section~\ref{sect 5}, we introduce flow vectors on connected Kauffman-Jones states and develop the connection to spanning trees of the Tait graph. Theorem~\ref{thm intro 6.6} on the formula for the $F$-polynomial is proved in Section~\ref{sect 6}. 
 Section~\ref{sect 7} is devoted to our formula for the Alexander in terms of spanning trees of the Tait graph in Theorem~\ref{thm intro 7.1}.
The new poset structure on Crowell trees is introduced in Section~\ref{sec:Crowell-trees}  using the notion of inosculation pairs that we define. In Section~\ref{sec: posetstruct}, we prove Corollary~\ref{thm:alexander-poly-altern'} showing that our formula for the Alexander polynomial generalizes the one of Crowell. Section~\ref{sec jones} contains the proof of Theorem~\ref{thm intro 8.5} providing a new formula for the Jones polynomial. This section is mostly independent of the rest of the paper.

For a list of notation, see Table~\ref{table 1}.

%
\subsection{Acknowledgements}
The first author gratefully acknowledges the support of the ANR grant ANR-24-CPJ1-0026-01 at Universit\'e Clermont Auvergne - LMBP. She also acknowledges partial support from grants provided by the Ministry of Research, Innovation and Digitisation, CNCS - UEFISCDI, project numbers  PN-IV-P2-2.1-TE-2023-2040 and PN-IV-P1-PCE-2023-2001, within PNCDI IV. 
The second author acknowledges support by the EPSRC Programme grant 
EP/W007509/1. The third author was supported by the NSF grant DMS-2348909.

 \textbf{AI declaration}: AI was used solely in one place, namely for proofreading and for checking the sign 
contribution in Theorem $1.5$. The authors developed all the mathematical results, proofs and 
arguments without any AI input.
\tableofcontents
 
\begin{table}
\begin{tabular}{ll}

 $\mathcal{A}_a^D$ & Kauffman-Alexander states of the link diagram $D$ relative to the segment $a$\\[0.1pt]
$\vec D$& Crowell graph of the link diagram $D$\\
$\mathbf{d}(\sigma)$& flow vector of the connected Kauffman-Jones state $\sigma$\\
$F_{T(a)}$ & $F$-polynomial of the diagram module $T(a)$\\[1pt]
$G$&Tait graph \\
 $\overline G$& dual Tait graph\\
$J_L(t)$& Jones polynomial of the link $L$\\
 $J^D$& Kauffman-Jones states of the link diagram $D$\\
 $J^{D,c}$& connected Kauffman-Jones states of the link diagram  $D$\\
$l(H)$& sign weight of the spanning tree $H$ of the Tait graph \\
 $St(G)$ & set of spanning trees of the Tait graph\\
 $sp(G) $& set of spanning subgraphs of the Tait graph\\
 $Tr(x)$ & oriented rooted spanning trees of the Crowell graph with root $x$\\
  $\overline{Tr}(w)$ & oriented corooted spanning trees of the Crowell graph with coroot $w$\\
$w_a(H)$ &angle weight of the spanning tree $H$ of the Tait graph\\
$w_{a,\mathbb{Z}}(H)$ &integral angle weight of the spanning tree $H$ of the Tait graph\\
$w_K(\mathcal{S})$ & Kauffman weight of the Kauffman-Alexander state $\mathcal{S}$ \\
$w_C(T)$ & Crowell weight of the tree $T$ \\
$\varpi(H)$ & edge weight of a subgraph $H$ of the Tait graph\\
\\
$\Delta_L(t)$& Alexander polynomial of the link $L$\\
$\chi_a$& bijection from $J^{D,c}$ to $Tr(x)$\\
$(\chi_a,\overline \chi_a)$& bijection from $J^{D,c}$ to $\prod_a$\\
$\varphi_a$ & bijection from $\mathcal{A}_a^D$  to  $J^{D,c}$\\
$\psi_A$ & specialization from $F$-polynomials to the Alexander polynomial\\ 
$\prod_a$ & set of inosculation pairs relative to the segment $a$\\
 \ \\
\end{tabular} 
\caption{List of notation}
\label{table 1} 
\end{table}

%
\section{Preliminaries}\label{sec:preliminaries}

Let $L$ be an oriented link and let $D$ be a diagram for $L$. Throughout, we will assume without loss of generality that the link is {\em prime}, which means it is not a non-trivial connected sum 
of two non-trivial links. 
We use the word \emph{segment} of $D$ for the segment of a strand  from one crossing point to the next.
The segments bound the {\em regions} of the diagram.  A diagram with $n$ crossings thus has $2n$ segments and $n+2$ regions. 
We say that a segment  of a diagram is {\em alternating} if it 
links an under-crossing and an overcrossing. A diagram is {\em alternating} if all segments are alternating.
A link is called alternating if it admits an alternating diagram.

\subsection{Kauffman-Alexander states}

\begin{defn}\label{def:Kauffman-Alexander}\cite{K83} A {\em Kauffman-Alexander state $\mathcal{S}$ of $D$ relative to a segment $a$} is a set of pairs $(x,R)$ where $x$ is a crossing point and $R$ is a region incident to $x$ but not incident to the segment $a$ such that
\begin{enumerate}
\item[(i)] each crossing point appears exactly once in $\mathcal{S}$; 
\item[(ii)] each region, except the two regions at segment $a$, appears exactly once in $\mathcal{S}$. 
\end{enumerate}

The pairs $(x,R)$ are called $\mathcal{S}$-\emph{markers} (or simply \emph{markers}) and are often depicted as dots in the diagram. The two regions incident to $a$ are labeled by a star $\ast$ and are also called \emph{starred regions}.

The set of all Kauffman-Alexander states of $D$ relative to a segment $a$ is denoted by $\cA_a^D$. 
\end{defn}



\begin{figure}[H]
\centering
\includegraphics[scale=.74]{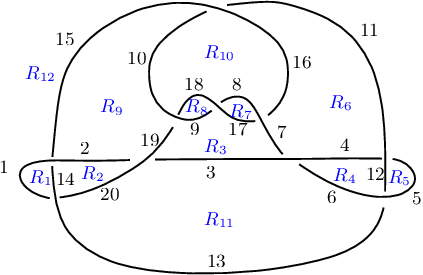}
\hskip.5cm
\includegraphics[scale=.74]{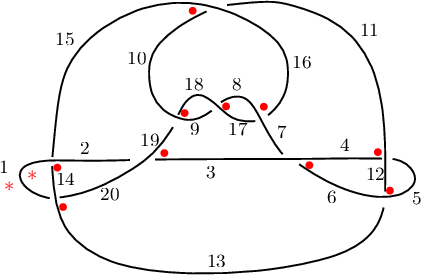}
\caption{A knot diagram $D$ and a Kauffman-Alexander state $\cS$ (rel. to $1$) on it.}
\label{fig:diagram-state}
\end{figure}

\begin{example}\label{ex:D-and-KA}
The left hand of Figure~\ref{fig:diagram-state} shows a knot diagram with  10 crossing point, 20 segments and 12 regions. The right hand shows a Kauffman-Alexander state $\cS$ for $D$ relative 
to segment $1$.
\end{example}





In \cite{K83}, Kauffman introduced a partial order on the set 
$\cA_a^D$.

\begin{figure}
\centering 
\Large\scalebox{0.8}{
\begingroup%
  \makeatletter%
  \providecommand\color[2][]{%
    \errmessage{(Inkscape) Color is used for the text in Inkscape, but the package 'color.sty' is not loaded}%
    \renewcommand\color[2][]{}%
  }%
  \providecommand\transparent[1]{%
    \errmessage{(Inkscape) Transparency is used (non-zero) for the text in Inkscape, but the package 'transparent.sty' is not loaded}%
    \renewcommand\transparent[1]{}%
  }%
  \providecommand\rotatebox[2]{#2}%
  \newcommand*\fsize{\dimexpr\f@size pt\relax}%
  \newcommand*\lineheight[1]{\fontsize{\fsize}{#1\fsize}\selectfont}%
  \ifx\svgwidth\undefined%
    \setlength{\unitlength}{300.00007209bp}%
    \ifx\svgscale\undefined%
      \relax%
    \else%
      \setlength{\unitlength}{\unitlength * \real{\svgscale}}%
    \fi%
  \else%
    \setlength{\unitlength}{\svgwidth}%
  \fi%
  \global\let\svgwidth\undefined%
  \global\let\svgscale\undefined%
  \makeatother%
  \begin{picture}(1,0.19999995)%
    \lineheight{1}%
    \setlength\tabcolsep{0pt}%
    \put(0,0){\includegraphics[width=\unitlength,page=1]{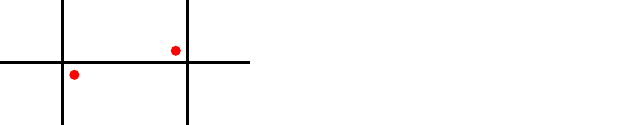}}%
    \put(0.19499992,0.06999994){\makebox(0,0)[lt]{\lineheight{1.25}\smash{\begin{tabular}[t]{l}$j$\end{tabular}}}}%
    \put(0,0){\includegraphics[width=\unitlength,page=2]{figtransposition.pdf}}%
    \put(0.79499964,0.06999994){\makebox(0,0)[lt]{\lineheight{1.25}\smash{\begin{tabular}[t]{l}$j$\end{tabular}}}}%
    \put(0,0){\includegraphics[width=\unitlength,page=3]{figtransposition.pdf}}%
  \end{picture}%
\endgroup%
}
\caption{Transposition at segment $j$. The state $\mathcal{S}'$ on the right is obtained from  the state $\mathcal{S}$ on the left by the counterclockwise transposition at segment $j$, hence  $\mathcal{S}\lessdot\mathcal{S}'$. 
}
\label{fig:transposition}
\end{figure}

\begin{defn}\label{def:transposition}
Let $\cS$ and $\cS'$ be two Kauffman-Alexander states relative to a segment $a$ for a link diagram $L$. We say that $\cS'$ {\em is obtained from $\cS$ by a counterclockwise transposition at a segment $j$} if $\cS'$ is obtained from $\cS$ by switching two markers at the segment $j$ exactly as 
in Figure~\ref{fig:transposition}. 
\end{defn}

If $\cS'$ is obtained from $\cS$ by a sequence of counterclockwise transpositions, we set $\cS<\cS'$. This defines a partial order on the set of all Kauffman-Alexander states.
We write $\cS\lessdot \cS'$ 
if $\cS'$ is obtained from $\cS$ by a single counterclockwise transposition (i.e. for the covering relation). 
For prime links, Kauffman showed that there is a unique minimal and a unique maximal state.

\subsubsection{A relation to cluster algebras and representation theory}\label{sec bms}

Recently, a connection to cluster algebras and representation theory of quivers has been developed. 
In \cite{BMS1,BMS2} the authors define a quiver $Q$ as follows. The vertices $Q_0$ of $Q$ are the segments of the diagram $D$ and the arrows of $Q$ go clockwise around the crossing points. Furthermore the arrows of any 2-cycles that arise from bigons in the knot diagram are removed from $Q$. From this quiver one obtains a cluster algebra $\mathcal{A}(Q)$ and an associative non-commutative  algebra $A$ defined as the quotient of the path algebra of $Q$ by the Jacobian ideal of a potential on $Q$.

For every given segment $a$, there is an $A$-module $T(a)$ such that the poset of submodules of $T(a)$ is isomorphic to the poset of Kauffman-Alexander states relative to $a$. The $F$-polynomial of $T(a)$ is a polynomial in several variables $\mathbf{y}=(y_i)_{i\in Q_0}$ that is defined as $\sum_M  \mathbf{y}^{\underline{\dim}\, M}$, where the sum runs over all submodules $M$ of $T(a)$ and $\underline{\dim}\, M$ is the dimension vector of the quiver representation $M$. Thus under the aforementioned bijection of posets one can think of the $F$-polynomial as a state sum over Kauffman-Alexander states. 

One of the main results in \cite{BMS1} is that for each segment $a$, the $F$-polynomial of the module $T(a)$ specializes to the Alexander polynomial, and the specialization is independent of the choice of $a$. In \cite{BMS2}, the relation to cluster algebras is established by realizing a cluster that corresponds precisely to the direct sum of all $T(a)$, such that the $F$-polynomials of the cluster variables are the same as the $F$-polynomials of the $T(a)$. 

In \cite{CDR14} similar results are obtained using a different approach via the dimer combinatorics of the double overlaid Tait graph. 
Applications to knot theory are given in \cite{MMSBV24,BMS3} 
and a partial generalization, replacing knot diagrams by planar graphs, is developed in~\cite{CIFLM26}. 
The  cluster algebras arising from knot theory in this way form an interesting class of cluster algebras that has not been studied before.
%
\subsection{Kauffman-Jones states}

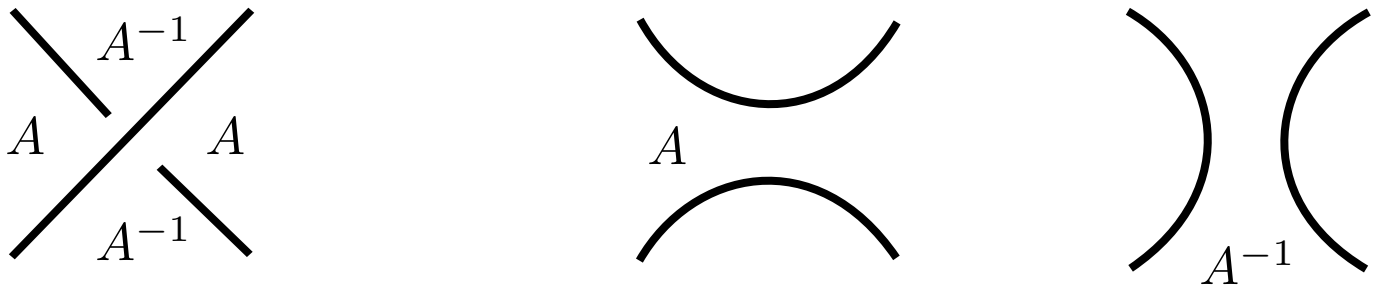
\begin{figure}
\centering
\begingroup%
  \makeatletter%
  \providecommand\color[2][]{%
    \errmessage{(Inkscape) Color is used for the text in Inkscape, but the package 'color.sty' is not loaded}%
    \renewcommand\color[2][]{}%
  }%
  \providecommand\transparent[1]{%
    \errmessage{(Inkscape) Transparency is used (non-zero) for the text in Inkscape, but the package 'transparent.sty' is not loaded}%
    \renewcommand\transparent[1]{}%
  }%
  \providecommand\rotatebox[2]{#2}%
  \newcommand*\fsize{\dimexpr\f@size pt\relax}%
  \newcommand*\lineheight[1]{\fontsize{\fsize}{#1\fsize}\selectfont}%
  \ifx\svgwidth\undefined%
    \setlength{\unitlength}{315.15774464bp}%
    \ifx\svgscale\undefined%
      \relax%
    \else%
      \setlength{\unitlength}{\unitlength * \real{\svgscale}}%
    \fi%
  \else%
    \setlength{\unitlength}{\svgwidth}%
  \fi%
  \global\let\svgwidth\undefined%
  \global\let\svgscale\undefined%
  \makeatother%
  \begin{picture}(1,0.19291683)%
    \lineheight{1}%
    \setlength\tabcolsep{0pt}%
    \put(0,0){\includegraphics[width=\unitlength,page=1]{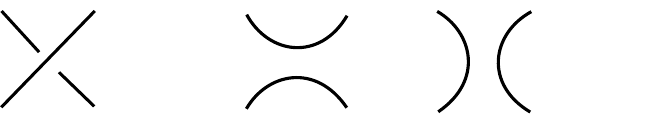}}%
    \put(0.70841978,0.01331554){\color[rgb]{0,0,0}\makebox(0,0)[lt]{\lineheight{1.25}\smash{\begin{tabular}[t]{l}$A^{-1}$\end{tabular}}}}%
    \put(0.38001274,0.08470842){\color[rgb]{0,0,0}\makebox(0,0)[lt]{\lineheight{1.25}\smash{\begin{tabular}[t]{l}$A$\end{tabular}}}}%
    \put(-0.0019391,0.0906578){\color[rgb]{0,0,0}\makebox(0,0)[lt]{\lineheight{1.25}\smash{\begin{tabular}[t]{l}$A$\end{tabular}}}}%
    \put(0.05160557,0.02759411){\color[rgb]{0,0,0}\makebox(0,0)[lt]{\lineheight{1.25}\smash{\begin{tabular}[t]{l}$A^{-1}$\end{tabular}}}}%
    \put(0.05160557,0.14658211){\color[rgb]{0,0,0}\makebox(0,0)[lt]{\lineheight{1.25}\smash{\begin{tabular}[t]{l}$A^{-1}$\end{tabular}}}}%
    \put(0.11704897,0.0906578){\color[rgb]{0,0,0}\makebox(0,0)[lt]{\lineheight{1.25}\smash{\begin{tabular}[t]{l}$A$\end{tabular}}}}%
  \end{picture}%
\endgroup%

\caption{A crossing point (left) with the two resolutions (center and right).}
\label{fig:smoothingJ}
\end{figure}

\begin{defn}\label{def:Kauffman-Jones} 
A \emph{Kauffman-Jones state of $D$} is a choice of resolving (smoothing) each crossing of $D$ by one of the two resolutions shown in Figure \ref{fig:smoothingJ}. 

The set of all Kauffman-Jones states of $D$ is denoted by $J^{D}$. 

\end{defn}
The total number of Kauffman-Jones states for a diagram with $n$ crossing points is $2^n$, because there are two choices at every crossing point. Since every crossing point is smoothed, each state consists of a union of disjoint, potentially nested circles. These circles  are called {\em state circles}. See the right hand of Figure~\ref{fig:bijection example} for an example.

\begin{defn}
A Kauffman-Jones state is {\em connected} if it consists of a single state circle. 
\end{defn}

 We write $J^{D,c}$ for the set of all connected Kauffman-Jones states. Elements of $J^{D,c}$ will also be called {\em Kauffman-Jones circles}. 

\section{Kauffman-Alexander states are in bijection with connected Kauffman-Jones states}\label{sect 3}

This section contains our first main result. It is easy to associate to every Kauffman-Alexander state  a Kauffman-Jones state by choosing the smoothing at a given crossing point  according to the position of the marker at that point,  see below. It is less obvious that every connected Kauffman-Jones state arises this way and that no two Kauffman-Alexander states relative to a segment $a$ produce the same Kauffman-Jones state.

As before, let $D$ be a diagram of a link $L$, and let $a$ be a segment of $D$. Recall that $\cA_a^D$ is the set of all Kauffman-Alexander states relative to $a$ and $J^{D,c}$ is the set of all connected Kauffman-Jones states of $D$. 
We write $J^D$ to denote the set of Kauffman-Jones states of $D$.


 The bijection will be given by the map $\varphi_a:  \mathcal{S}\mapsto \varphi(\mathcal{S})$
where the Kauffman-Jones state $\varphi(\mathcal{S})$ is defined by smoothing every crossing point $x$ so that the region with the $\mathcal{S}$-marker at $x$ gets connected with the region across from it.
 We will show that the image is in fact contained in $J^{D,c}$.
\[
\varphi_a: \cA_a^D \to J^{D,c}, \quad \mathcal{S}\mapsto \varphi(\mathcal{S})
\]

\begin{figure}
\centering
\includegraphics[scale=.8]{figures/diagram-KA-state.eps}
\hskip.5cm
\includegraphics[scale=.8]{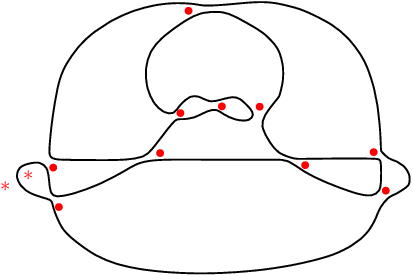}
\caption{A Kauffman-Alexander state relative to segment $1$ (left) and its image under the bijection $\varphi_1$ (right).}
\label{fig:bijection example}
\end{figure}

An example is shown in 
Figure~\ref{fig:bijection example}.

\begin{thm} 
\label{thm:bijection} 
Let $D$ be a diagram of an oriented link and let $a$ be a segment of $D$. The map $\varphi_a$ is a bijection from Kauffman-Alexander states to connected Kauffman-Jones states. 
\end{thm}
\begin{proof} If the diagram has no crossing point, then both sets are empty. So we can assume that $D$ has at least one crossing point. We must show that the map $\varphi_a$ is well defined and bijective.

\smallskip

\noindent{\bf Step I: The map $\varphi_a$ is well defined.} 
From the definition, it is clear that $\varphi_a(\mathcal{S})$ is a Kauffman-Jones state. We only need to show that it is connected. 

Let $\cS\in \cA_a^D$ be a Kauffman-Alexander state and let us write $\sigma:=\varphi_a(\cS)$ for its image. Let $C$ be one of the state circles in $\sigma$. 
We denote by $\mathring{C}$ the bounded region of the plane with boundary $C$ (it may contain other state circles).

Consider a crossing of $D$ along $C$. Let $R_1$ be a region of $D$ adjacent to this crossing and 
contained in $\mathring{C}$. 
At this crossing, the marker is either outside of $\mathring{C}$ 
or belongs to $\mathring{C}$. 
We distinguish the following 
cases (see Figure~\ref{fig:markers}): 

\begin{enumerate}[label=(\roman*)]
\item  the marker is not in nor across the region $R_1$; 
\item the marker is in $R_1$ or across from $R_1$, say in the region $R_2$. 
\end{enumerate}

\begin{figure}[H]
\centering
\includegraphics[scale=0.3]{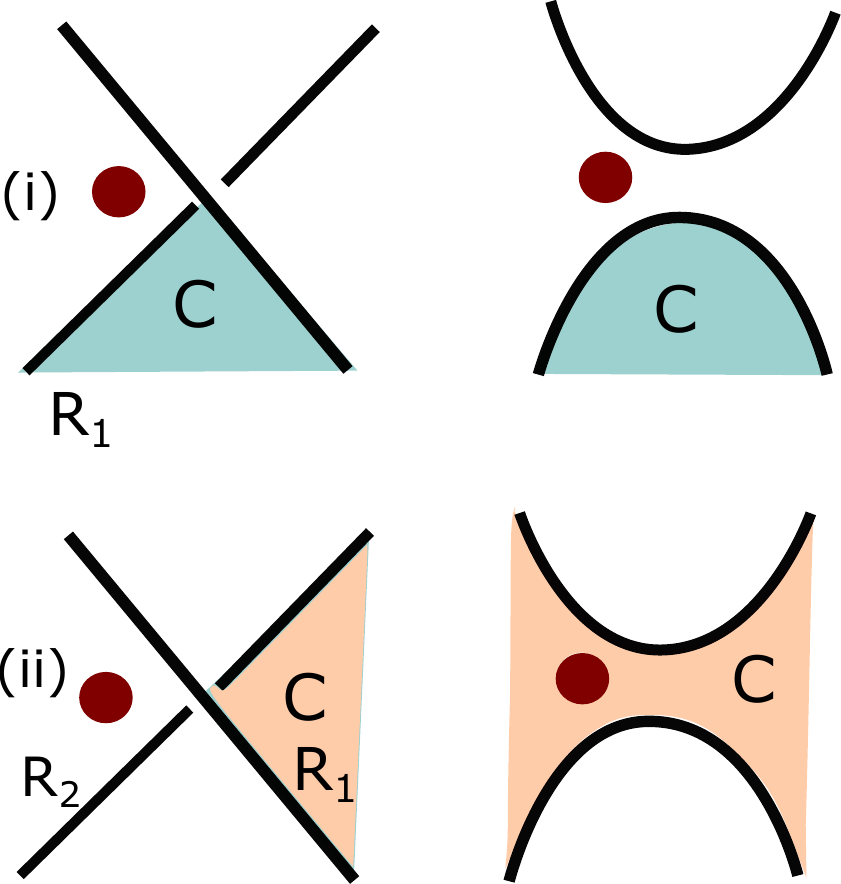}
\caption{Two types of smoothing at a crossing.}
\label{fig:markers}
\end{figure}

After having performed all the smoothings according to the definition of $\varphi_a$, 
the component 
$C$ of $\sigma$ bounds a union of regions of the link diagram $D$. 
If the marker is as in case (i), it is not in $\mathring{C}$ while for (ii), it is contained in $\mathring{C}$. 
Also note that for any type (ii) crossing, we join two adjacent regions of $C$ while a type (i) crossing does not join adjacent regions of $C$.

We first assume that the state circle $C$ does not contain any circles in its interior $\mathring{C}$ and so $\mathring{C}$ is simply connected.

If all crossings bounding $R_1$ are of type (i), then $R_1$ is the entire interior of the state circle  $\mathring{C}=R_1$, and $R_1$ does not contain any $\mathcal{S}$-marker.
In particular, since the diagram has at least one crossing, this means that the region $R_1$ is one of the two starred regions that are incident to the  segment $a$. Moreover, since all markers at $R_1$ are of type (i) there must be one marker at the segment $a$, a contradiction.

Now, let us suppose that there exists a type (ii) crossing along $R_1$. 
We denote the 
corresponding marker by $m_1$ and let $R_2$ be the region containing $m_1$ or across from $m_1$ (as in the second picture of Figure~\ref{fig:markers}). 
After the smoothing at $m_1$ we get 
\begin{equation*}
  R_1 \cup R_2 \subseteq  \mathring{C}.
\end{equation*}
Inductively, we conclude that  $\mathring{C}$ is the union of regions 
\[
\{ R_1,...,R_n\}
\] 
along exactly $n-1$ markers 
of type $ii)$
which we denote as 
\[
\{m_1,...,m_{n-1}\}.
\]

Because of our assumption that $C$ is simply connected, this implies that exactly one of the regions 
in $\mathring{C}$  
does not contain a marker. We denote it by $R_j$. This region cannot be the unbounded region since $R_j \subseteq  \mathring{C}.$

On the other hand, we know 
from Definition~\ref{def:Kauffman-Alexander}  
that there are precisely two regions without markers, namely the two starred regions which share the fixed segment $a$ of the diagram. 
Therefore, $R_j$ is the 
region inside $C$ among these two and $R_j$ shares the segment $a$ with the other starred region, which is outside of $C$.
%
%
We have proved the following lemma. 
\begin{lemma}\label{lem213}
Every state circle $C$ in $\varphi_a(\mathcal{S})$ that does not contain any circles in its interior must contain the segment $a$. \qed
\end{lemma}

Now suppose that our state circle $C$ is contained in the interior of another state circle $C'$ of $\varphi_a(\mathcal{S})$, and assume without loss of generality that there is no state circle separating the two, that is, if $C''$ is a state circle such that $\mathring{C}\subset \mathring{C''}\subset\mathring{C'}$ then $C=C''$ or $C''=C'$.  We show that 
such a state circle $C'$ cannot exist.
Under the smoothing map $\varphi_a$, the circle $C$ is obtained from a sequence $x'_1,s_1',x'_2,s_2',\ldots,x'_k,s_k',x_1'$ of crossing points $x'_i$ and segments $s'_i$ such that $s_i'$ connects $x'_i$ to $x'_{i+1}$ in the link diagram $D$, where the indices are modulo $k$. Moreover, the markers $m_1',\ldots,m_k'$ at these crossing points are all of type (i), see Figure~\ref{fig213}.

\begin{figure}
\huge\scalebox{0.5}{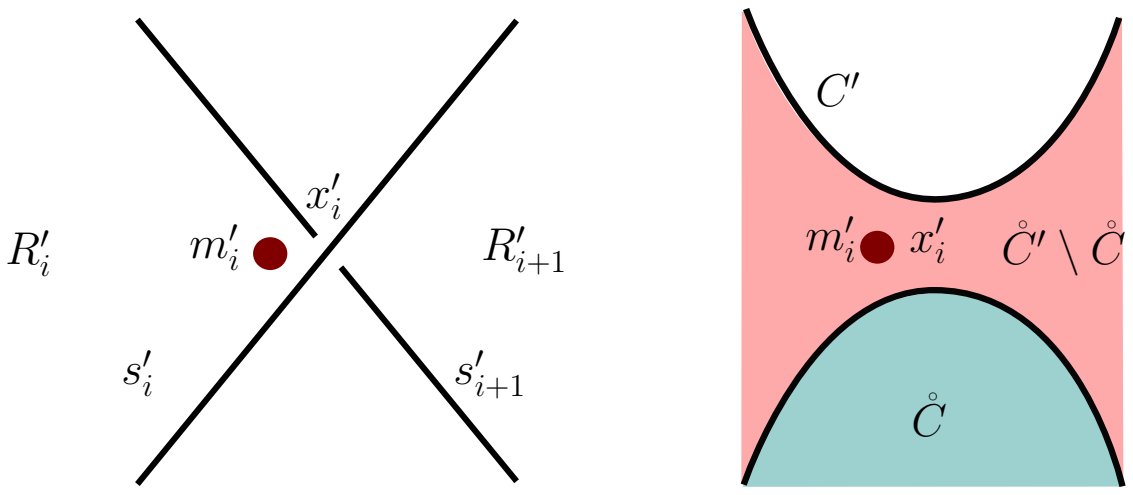}
\caption{Proof that there are no nesting circles. After the smoothing at  the crossing point $x_i'$, the marker $m_i'$ and the crossing point lie inside $\mathring{C}'\setminus\mathring{C}$.}
\label{fig213}
\end{figure}

In particular, the crossing points $x_i'$ and their markers $m_i'$ lie inside $\mathring{C}'\setminus \mathring{C}$ after the smoothing. Moreover, the region $R_i'$ of $D$ that contains the marker $m_i'$ also lies in $\mathring{C}'\setminus \mathring{C}$. Since $\mathring{C}'\setminus \mathring{C}$ is topologically an annulus, it contains exactly $k$ such regions $R_1',\ldots,R_k'$, each of which contains exactly one marker.

On the other hand, each of the segments $s_i'$ on $C$ is incident with two regions of $D$, one of which lies inside $C$ and the other inside $\mathring{C}'\setminus \mathring{C}$. From our analysis of $C$ above, we know that one of the $s_i'$ must be equal to the segment $a$, and therefore, the two adjacent regions of $s_i'$ do not contain any markers, by definition of the Kauffman-Alexander states. Thus, there is a region in $\mathring{C}'\setminus \mathring{C}$ that does not contain a marker, a contradiction to the previous paragraph. 

This shows that the circle $C$ is not contained in the interior of another state circle.
In particular, every state circle in $\varphi_a(\mathcal{S})$ satisfies the condition in Lemma~\ref{lem213}, and therefore the lemma implies that every state circle contains the segment $a$. Since every segment can only be in one state circle, we conclude that $C$ is the only state circle in $\varphi_a(\mathcal{S})$. So 
$\varphi_a(\cS)$ is connected and our map $\varphi_a$ is well defined.

\smallskip
    
\noindent {\bf Step II: The map $\varphi_a$ is bijective.} 
 Let $\sigma \in J^{D,c}$ be a connected Kauffman-Jones state. We want to show that there exists a Kauffman-Alexander state $\cS$ with 
$\varphi_a(\cS)=\sigma$ 
and that this $\cS$ is the only one mapping to $\sigma$ under $\varphi$.  
We start by constructing such a state $\cS$. 
Since $\sigma$ is a single circle,
its complement in the plane consists of two connected components, that is 
\[
\mathbb R^2 \setminus \sigma=
T_1\ \dot{\cup}\ T_2
\] 

Let us suppose that $T_1$ is unbounded and $T_2$ is bounded. 
\begin{figure}[H]
\centering
\includegraphics[scale=0.5]{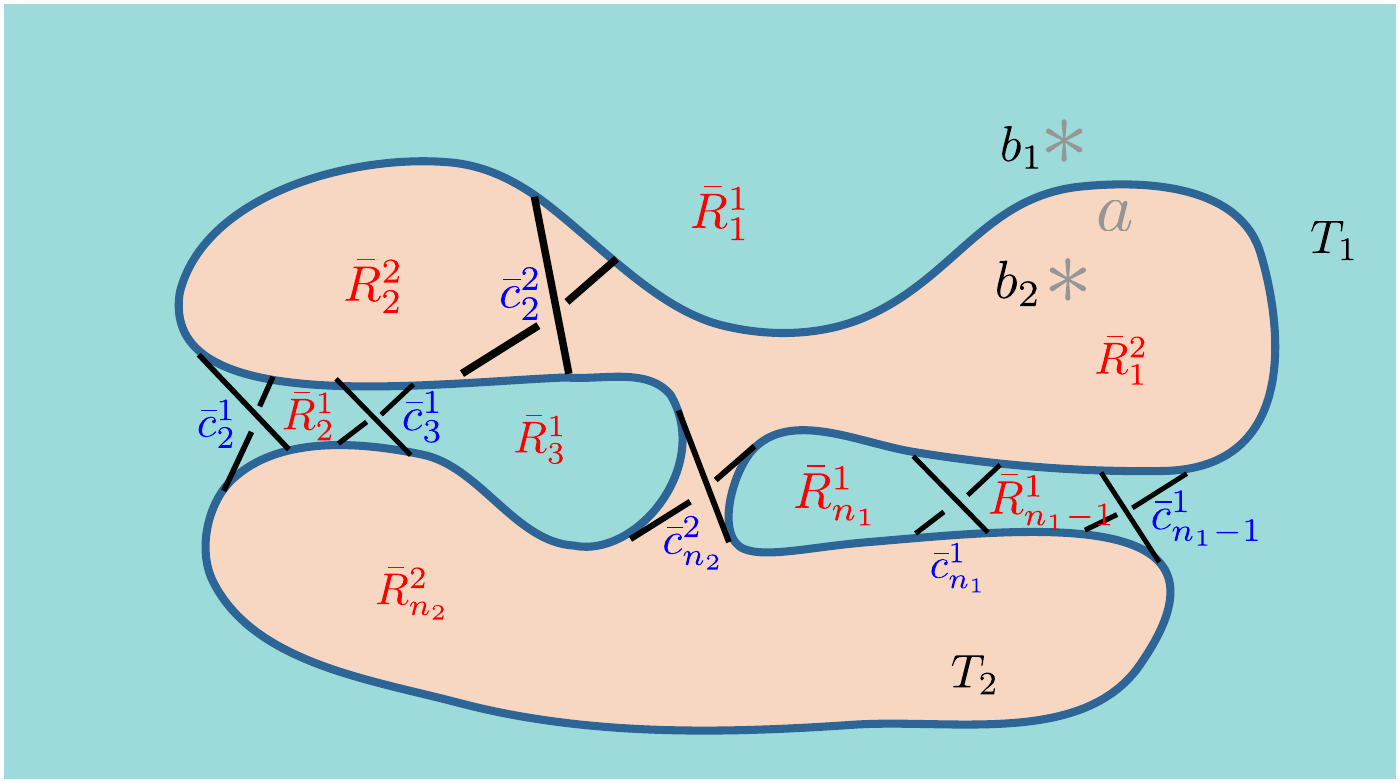}
\caption{The Kauffman-Jones state on the knot diagram and the associated regions.}
\label{fig:smoothing-regions}
\end{figure}

Since the segment $a$ is part of the circle $\sigma$, 
we know that each of the regions $T_1,T_2$ 
is one of the star regions incident 
with $a$.
We denote the star in $T_i$ by $b_i$ (see Figure~\ref{fig:smoothing-regions}).

For $i=1,2$, we write 
\[
R^i_1,\cdots, R^i_{n(i)}
\]
to denote the regions (of $D$) belonging to the component $T_i$. 
We define $H^i$ to be the graph whose vertices are indexed by these regions and whose edges are given by the crossing points between them. 
Since $T_2$ is simply-connected, the graph $H^2$ is a tree (in fact it is a spanning tree of the Tait graph of the diagram; we will come back to this in  Section~\ref{sec:tait}). We use this tree to construct a Kauffman-Alexander state $\cS$ 
by prescribing a marker distribution to the regions.

We start with $T_2$ and place markers in it 
along paths in the graph $H^2$, inductively.

Let $R_1^2$ be the region that contains $b_2$, the unique $\ast$ in $T_2$. Given an arbitrary region $R_m^2$, let $R_1^2,R_2^2,\ldots,R_m^2$ be the unique path in $H^2$ from $R_1^2$ to $R_m^2$. 
We write $c_1,\dots, c_{m-1}$ to denote the crossings of $D$ met along this path. 
At every crossing $c_k$, the marker must be either in $R^2_k$ or $R^2_{k+1}$. At $c_1$, the marker cannot be in $R^2_1$ because $R^2_1$ is a starred region. Thus the $c_1$ marker lies in $R^2_2$. Inductively, we see that the $c_k$ marker lies in $R^2_{k+1}$, for all $k=1,2,\ldots, m$, see Figure~\ref{fig:smoothing}. 
This shows that the Kauffman-Alexander state is uniquely determined at every crossing point inside or on the boundary of $T_2$.

For the remaining crossings (arising from the 
component with the unbounded region) we can use the same inductive procedure by compactifying the plane to the sphere and exchanging the roles of the two connected components. 
This completes the placement of markers and the construction of a 
Kauffmann-Alexander state $\cS$ 
relative to  the segment $a$. 
We denote this state by $r^a(\sigma)$.



\begin{figure}[H]
\centering
\includegraphics[scale=0.4]{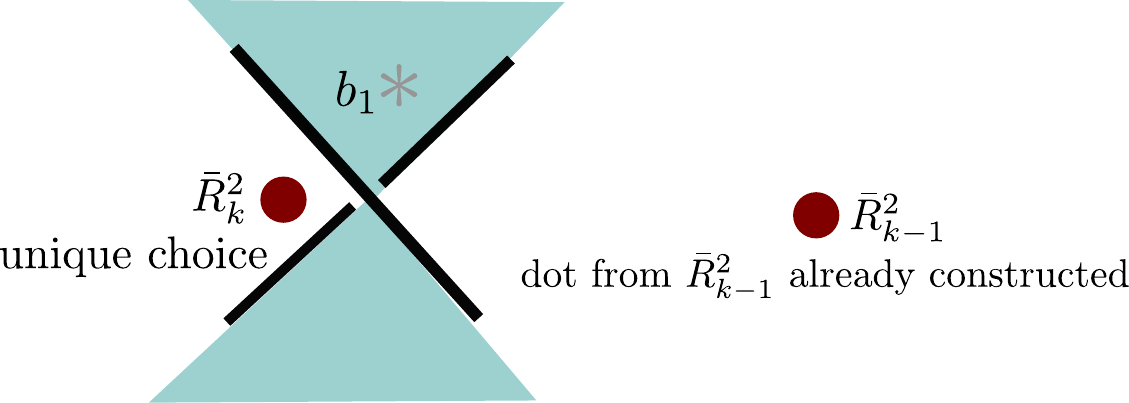}
\caption{
Unique choice for the Kauffman-Alexander state at step $k$.}
\label{fig:smoothing}
\end{figure}



Thus $r^a$ is a map from  connected Kauffman-Jones states to Kauffman-Alexander states relative to the segment $a$. 

%
Since there was no choice for the placement of the markers, the map $r^a$ is injective. 

We note that the markers are exactly placed so that at each crossing, the smoothing 
corresponding to the marker produces $\sigma$. 
Therefore, 
$\varphi_a$ and $r^a$ 
are inverse to each other, i.e.,
\[
\varphi_a(r^a(\sigma))=\sigma.
\]
So $\varphi_a$ is surjective and $r^a$ injective. 

To show that  $\varphi_a$ is injective, suppose that two Kauffman-Alexander states $S,S'$  relative to segment $a$ are mapped to the same Kauffman-Jones state $\sigma$ under $\varphi^a$. Consider the tree defined by the interior of $\sigma$, with its root at the unique starred region. In the starred region there are no markers, so the two states $S,S'$ agree there. Proceed by induction to show that at every crossing the position of the markers of $S,S'$ must agree.
This concludes the proof. 
\end{proof}

\begin{remark} 
The domain of the bijection $\varphi_a$ depends on the choice of a segment $a$ in the diagram $D$, however, the codomain of $\varphi_a$ does not. For every segment $a$ the inverse map $r^a$ gives a different realization of the connected Kauffman-Jones states inside the poset $\cA_a^D$. It may be interesting to study how certain  poset element properties (e.g. maximum, minimum, join-irreducible) of a given Kauffman-Jones state depends on $a$.

\end{remark}

\begin{figure}
\centering
\includegraphics[scale=.8]{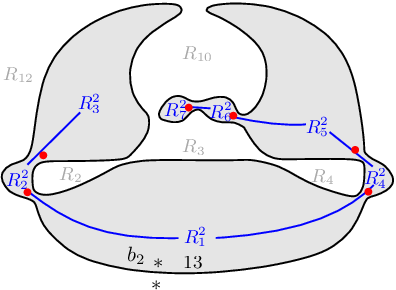}
\hskip 1cm
\includegraphics[scale=.8]{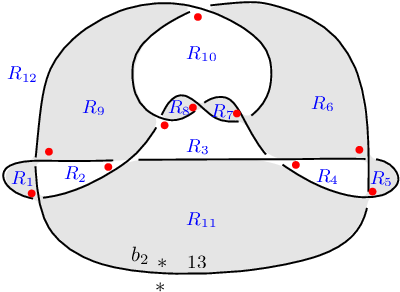}
\caption{A state $\sigma\in J^{D,c}$ and the construction of the state $r^{13}(\sigma)$.}
\label{fig:KJ-to-KA}
\end{figure}

\begin{example}\label{ex:KJ-to-KA}
We consider our running example, now for $a=13$. We start with the connected Kaufmann-Jones state as on the left in Figure~\ref{fig:KJ-to-KA} (in the figure, we have shaded the interior of $\sigma$ and the regions of the state). 
Here, the graph $H^2$ is a line with $8$ vertices (the regions labeled in grey are as in the notation of Figure~\ref{fig:diagram-state}). We start from $R_1^2$ with the path to $R_2^2$, putting a marker inside $R_2^2$, near the crossing separating it from $R_1^2$. Then we iterate, placing six markers while moving from $R_1^2$ towards the (two) leaves of $H^2$. 
The markers for the regions $R_2,R_3,R_4, R_{10}$ of $D$ are then placed in a similar way, working with the tree $H^1$: Working from $R_{12}$ forwards (which has the star $\ast$), one places the four missing markers, resulting in the Kaufmann-Alexander state on 
the right in Figure~\ref{fig:diagram-state}. 
\end{example}

%
\section{Application of the bijection to the Kauffman bracket} 
\label{sec:kauffman-bracket}

As an application of the bijection in Theorem~\ref{thm:bijection}, we compute the contribution of the connected Kauffman-Jones states to the Kauffman bracket. 

Every crossing point can be smoothed in two different ways. The $A$-smoothing and the $A^{-1}$-smoothing, as shown in 
Figure~\ref{fig:smoothingJ}:  The $A$-regions at the crossing point lie clockwise from the overpassing segment. 
\begin{defn}\label{def:bracket}
Let $D$ be a link diagram and $\sigma$ a Kauffman-Jones state for it. 
\begin{enumerate} 
\item 
The {\em (Kauffman) bracket }
$\left< D\mid\sigma\right>$ of $D$ at $\sigma$ is the monomial $A^{i-j}$  in $\ZZ[A^{\pm 1}]$, where $i$ is the number of $A$-smoothings in $\sigma$ and $j$ the number of $A^{-1}$-smoothings. 
\item 

The {\em bracket of $D$}
is defined by the formula
\[
\left< D \right>:= \sum_{\sigma} \left<D\mid \sigma\right>
(-A^2-A^{-2})^{|\sigma|-1}
\in \ZZ[A^{\pm 1}]
\]
where 
{\em the sum runs over all $\sigma\in J^{D,c}$ and where} 
$|\sigma|$ denotes the number of circles in the smoothing of $\sigma$. 

\end{enumerate}
\end{defn}
Note that if $\sigma$ is connected then the term $(-A^2-A^{-2})^{|\sigma|-1}$ in (2) is equal to 1.
\smallskip

\begin{defn} 
The \emph{determinant} $\det(L)=|\Delta_L(-1)|$ of a link $L$ is the absolute value of the Alexander polynomial at $t=-1$, see for example ~\cite[p. 213]{Ro90}.
\end{defn}

\begin{remark} \label{rem det} If $L$ is an alternating link with an alternating diagram $D$, then $\det(L)$ is equal to the number of Kauffman-Alexander states of $D$ (relative to any segment), see for example \cite[Proof of Theorem 8.1]{BMS2}
\end{remark}

\begin{example} 
Consider the link diagram $D$ of our running example (left hand of Figure~\ref{fig:diagram-state}). 
\begin{itemize}
\item 
Let $\sigma=\varphi(\cS)$ where $\cS$ is the Kaufmann-Alexander state of the right hand in Figure~\ref{fig:diagram-state}. 
Then 
$\langle D,\sigma\rangle=A^{-2}$. 
\item 
For $\sigma$ as on the left hand of Figure~\ref{fig:KJ-to-KA} we have 
$\langle D,\sigma\rangle=A^{-2}$. 
\end{itemize}

The Alexander polynomial of this knot is $ \Delta =3t^{-3}-9t^{-2}+16t^{-1}-19+16t-9t^2+3t^3$ 
and thus its determinant is 75.
\end{example}

We have the following result. 
\begin{thm}\label{thm b}
For any alternating link diagram $D$, the restriction of the Kauffman bracket to the connected  Kauffman-Jones states is given by the following formula for some integer $b$.
\begin{eqnarray}\label{eq:bracket-b}
\sum_{\sigma \in J^{D,c} }\left<D\mid \sigma\right> =\det(L)\cdot A^{b}
\end{eqnarray}
\end{thm}

\begin{proof}
Each covering relation $\mathcal{S} < \mathcal{S}'$ in the poset of the Kauffman-Alexander states is given by a transposition at some segment $j$ of the link diagram as shown in Figure~\ref{fig:transposition}. 
If the segment $j$ is alternating then one of the two markers in either state lies clockwise from the overpass and the other lies counterclockwise from the overpass. Therefore, under our bijection  $\varphi=\varphi_a$ of Theorem~\ref{thm:bijection}, the corresponding smoothing in the Kauffman-Jones states 
has a factor $A A^{-1}$ in one of of the two states and $A^{-1}A$ in the other.
Thus if $j$ is an alternating segment and $\cS$, $\cS'$ as above, then $\left< D\mid \varphi(\mathcal{S}) \right>= \left< D\mid \varphi(\mathcal{S}') \right>=A^b,$ for some integer $b$. Hence, if the link diagram $D$ is alternating, then $\left< D\mid \varphi(\mathcal{S}) \right>=  A^b$, for every Kauffman-Alexander state $\mathcal{S}$. Now the statement follows from Theorem~\ref{thm:bijection} and Remark~\ref{rem det}.
\end{proof}

We will get back to the bracket in Section~\ref{sec jones}  where we give a formula for $b$ in  Corollary~\ref{cor:find-b}. 


\section{Correspondence between Kauffman-Jones lattice and the submodule lattice of the link diagram module}\label{sect 5}

We are interested in relations between knot theory, cluster algebras and representation theory of quivers. Such a relation is developed in \cite{BMS1,BMS2}, where the quiver $Q$ associated to a link diagram $D$ has as vertices the segments of $D$, and  the arrows in $Q$ go clockwise around the crossing points in $D$. The representations of this quiver and the corresponding generators of the cluster algebra carry information about the link $L$.
In \cite[Theorem 1.1]{BMS1}, the Alexander polynomial of $L$ is realized as a specialization of the $F$-polynomial of a module, called the link diagram  module, $T(a)$. We recall that this module depends on the choice of the segment $a$ and it is constructed as a representation of the quiver $Q$. 
Since $T(a)$ has a particular structure, its $F$-polynomial is expressed as a sum over all submodules of $T(a)$  as $F_{T(a)}=\sum_{L\subset T(a)} \mathbf{y}^{\underline{\dim}\, L}$, where ${\underline{\dim}\, L}$ is the dimension vector of $L$. The submodule lattice is isomorphic to the lattice of Kauffman states relative to segment $a$, \cite[Theorem 1.2]{BMS1}.
In particular, there is a bijection between Kauffman-Alexander states $\cS$ and submodules $M(\cS)$ of the link diagram module $T(a)$. We call the modules $M(\cS)$ \emph{state modules}. Under this, the minimal state corresponds to the zero module and the maximal state corresponds to $T(a)$.

In this section, we explain how to recover the state module $M(\cS)$ directly from the Kauffman-Jones state  circle $\varphi_a(\cS)$.
We start with a preparatory lemma.


\subsection{A lemma on checkerboard colorings}

Let $L$ be a link and $D$ a link diagram for it. 
A checkerboard coloring of $D$ 
is a partition of the regions of $D$ into white (unshaded) regions and shaded regions such that no two regions that share an edge have the same color. Such a coloring always exists (see the picture 
on the right in Figure~\ref{fig:KJ-to-KA} and the one on the left in Figure~\ref{fig:flow-example}.)

\begin{lemma}
\label{lem smoothing}
Let $D$ be  a link diagram with checkerboard coloring and let $\sigma\in J^{D,c}$ 
be a connected Kauffman-Jones state that contains a shaded region in its interior. Then the interior of $\sigma$ 
contains all shaded regions and every region in $\sigma$ 
is shaded.
\end{lemma}
\begin{proof}
The checkerboard coloring of $D$ induces a checkerboard coloring of $\sigma$ 
because each smoothing operation joins two regions of the same color. Now the result follows since $\sigma$ 
is connected.
\end{proof}

%
\subsection{ The Kauffman-Jones state determines the state module}

In this subsection, we construct the state module $M(\cS)$ directly from the Kauffman-Jones state $\sigma=\varphi_a(\cS)$.

We need to introduce some notation. Let $D$ 
be a link diagram with checkerboard coloring such that the unbounded region is white. Let $n$ be the number of crossings and label the regions of $D$ by $R_0,R_1,\ldots,R_k,R_{k+1},\ldots,R_{n+1}$ such that the shaded regions are $R_0,R_1,\ldots,R_k$. 


Let $\cS$ be a Kauffman-Alexander state relative to a segment $a$ of $D$ and denote the markers of $\cS$ by $m_i$, where $m_i\in R_i$ runs over all regions of $D$ except for the two regions incident to the segment $a$. 
We also introduce notation for the markers of the minimal state: Let $\cS^0$  $\in \cA_a^D$ be the minimal state relative to $a$ and denote its markers by $m_i^0\in R_i$.
For each marker $m$, let $x(m)$ be the crossing point incident to $m$.

Let $\sigma=\varphi_a(\cS)$ be the connected Kauffman-Jones state circle corresponding to $\cS$. By Lemma~\ref{lem smoothing}, the regions of $D$ in the interior of $\cS$ are the shaded regions $R_0,R_1,\ldots,R_k$, and we may assume without loss of generality that $R_0$ is incident to the segment $a$. Then the markers of $\cS$ in the interior of $\sigma$ are $m_1,\ldots,m_k$, where $m_i$ lies in the region $R_i$, for $i=1,2,\ldots k$, and $R_0$ contains no marker. 
    
We can think of $\sigma$ as a sequence (with $|Q_0|=2n$) 
\[
\sigma=(a=s_0,x_1,s_1,x_2,\ldots,s_{2n-1},x_{2n},s_{2n}=a),
\]
where each $x_i$ is a crossing point (i.e. is equal to $x(m)$ for a marker $m$) and each $s_i$ is a segment connecting $x_i$ and $x_{i+1}$, and the direction is clockwise along $\sigma$. Note that every segment of the link diagram appears exactly once in this sequence and every crossing point appears exactly twice. 

\begin{defn}\label{def:flow}
Let $D$ be a link diagram, $a$ a segment of $D$, $\cS\in \cA_a^D$ and $\sigma=\varphi_a(\cS)\in J^{D,c}$ with the notation as above. Let $R_0,R_1,\dots, R_k$ be the regions contained in  the interior of $\sigma$. 
\begin{enumerate}[label=(\alph*)]
\item 
For $i=1,\dots, k$, 
we define the $i$-th region \emph{flow path $w_{R_i}$ of $\sigma$ relative to segment $a$} 
as the subpath 
\[
w_{R_i}=(x(m_i^0),s_{i_1},\dots,s_{i_j},x(m_i))
\]  
of $\sigma$ from the crossing point of the marker $m_i^0$ of the minimal state $\mathcal{S}^0$ in region $R_i$ to the crossing point of the marker $m_i$ of the state $\mathcal{S}$ in region $R_i$ going clockwise along $\sigma$.
   
\item 
The \emph{flow vector of $\sigma$ relative to segment $a$} is the vector
\[
\mathbf{d}(\sigma)= \sum_{i:m_i\in \cS}\quad \sum_{\textup {segments}\atop\textup{$s_j$ in $w_{R_i}$}}  \mathbf{e}_j,
\]
where $\mathbf{e}_j$ is the standard basis vector of $\mathbb{R}^{2n}$.
\end{enumerate}
\end{defn}

The flow paths are parts of the boundaries of the regions $R_i$ contained in the interior of $\sigma$. 

We illustrate this with an example: 

\begin{figure}
\scalebox{0.6}{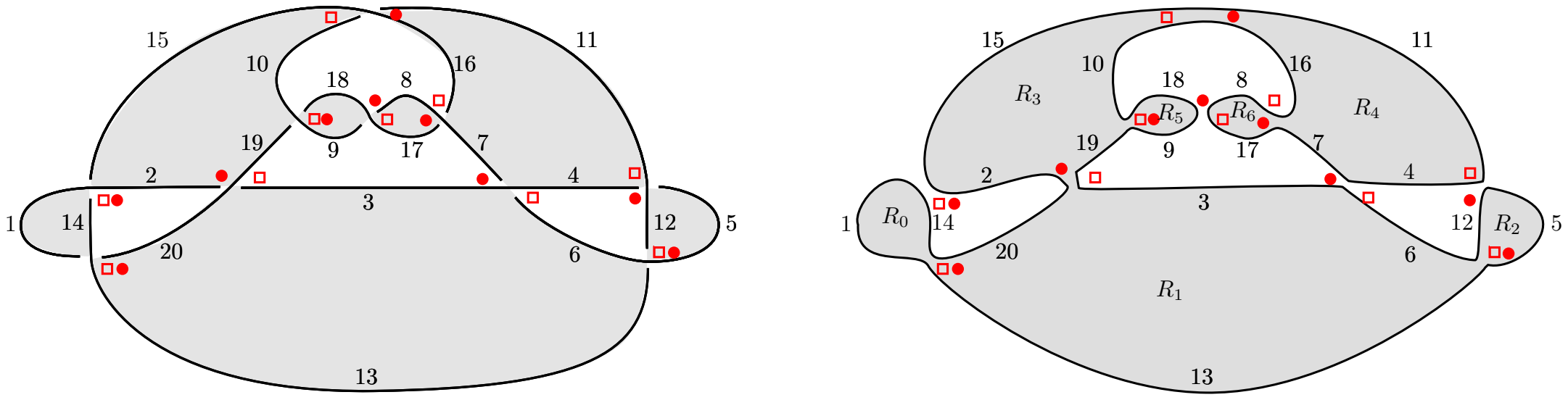}
\caption{Computing the flow vector for a state $\sigma=\varphi_1(\cS)$.}
\label{fig:flow-example}
\end{figure}

\begin{example}\label{ex:flow}
 We consider the diagram $D$ of our running example, with segment $a=1$. 
The left hand of Figure~\ref{fig:flow-example} shows a state $\cS$ with red dots as markers and the minimal state whose markers are indicated by red squares.

The top right picture shows the Kauffman-Jones circle $\sigma=\varphi_1(\cS)$ of the state $\cS$. 
The regions in the interior of $\sigma$ are labeled $R_0,R_1,\ldots,R_6$. The region $R_0$ has no markers since it is incident to the segment 1.
Here, 
\[
\begin{array}{lcl}
\sigma & = &(1,x_1,14,x_2=x(m_1),20,x_3=x(m_3),2,x_4,15,x_5=x(m_4),11,x_6,4,x_7,7,x_8=x(m_6),
\\ & & 17, x_9,8,x_{10},16,x_{11}=x(m_4), 10,
x_{12}=x(m_5),18,x_{13},9,x_{14}=x(m_5), \\ 
& & 19,x_{15}=x(m_3),3,x_{16},6,x_{17}=x(m_2),12,x_{18},5,x_{19}=x(m_2),13,x_{20})
\end{array}
\]
From now on we will only write the segments of the paths as the crossing points are determined by them.
So 
\[\sigma  = (1,14,20,2,15,11,4,7,17,8,16, 10,18,9,19,3,6,12,5,13).
\]

For the regions $R_1,\dots, R_6$, we have the following flow paths:
\begin{enumerate}
\item $w_1$ is stationary since the markers $m_1^0$ and $m_1$ are at the same position;
\item $w_2$ is stationary for the same reason;
\item $w_3=(10,18,9,19)$ is the subpath of $\sigma$ from $m_3^0$ to $m_3$ in clockwise direction;
\item $w_4=(4,7,17,8,16)$ is the subpath of $\sigma$ from $m_4^0$ to $m_4$ in clockwise direction;
\item $w_5$ is stationary;
\item $w_6=(8)$ is the subpath of $\sigma$ from $m_6^0$ to $m_6$ in clockwise direction. 
\end{enumerate}
The flow vector $\mathbf{d}(\sigma) $  thus is the sum $\mathbf{e}_{10}+\mathbf{e}_{18}+\mathbf{e}_{9}+\mathbf{e}_{19}+\mathbf{e}_{4}+\mathbf{e}_{7}+\mathbf{e}_{17}+\mathbf{e}_{8}+\mathbf{e}_{16}+\mathbf{e}_{8}$
and this is equal to 
$(0,0,0,1,0,\ 0,1,2,1,1,\ 0,0,0,0,0,\ 1,1,1,1,0)$.

\end{example}

\begin{thm}\label{thm:KJ-state-gives-module}
The Kauffman-Jones circle $\sigma=\varphi_a(\cS)$ together with the minimal state markers completely determines the module $M(\cS)$ of the Kauffman-Alexander state.  In particular, 
the flow vector of $\sigma$ 
is the dimension vector of the state module $M(\cS)$. 
\end{thm}

\begin{proof}
We proceed by induction on the length of a minimal path in the poset of Kauffman-Alexander states from $\cS^0$ to $\cS$. If $\cS=\cS^0$ then $m_i=m_i^0$ for all $i$, hence all paths $w_i$ are stationary, and thus 
$\mathbf{d}(\varphi_a(\cS))$ is the zero vector. On the other hand, the state module $M(\cS^0)$ is the zero module, so the result holds in this case. 

Now let $\cS\ne\cS^0$ and let $\cS^0\lessdot\cdots\lessdot \cS'\lessdot\cS$ be a path of minimal length   in the Hasse diagram of Kauffman-Alexander states.  Then $\cS$ is obtained from $\cS'$ by a single Kauffman transposition at some segment $b$. 
In particular, the dimension vectors satisfy the following identity
\[\underline{\dim}\, M(\cS)-\underline{\dim}\,M(\cS')=\mathbf{e}_b,\]
where $\mathbf{e}_b$ is the standard basis vector.

Since the transposition at $b$ applies to the state $\cS'$, the state $\cS'$ contains exactly two markers incident to $b$, one of which, say $m_i'$, lies in the interior of the circle $\sigma'=\varphi_a(\cS')$ and the other does not. Let $R_i$ be the region containing $m_i'$. The transposition at $b$ moves the marker $m_i'$ in clockwise direction inside the region $R_i$ along the segment $b$ to the marker $m $ of $\cS$, see Figure~\ref{fig:transposition}. 
By Lemma~\ref{lem smoothing}, the region $R_i$ lies in the interior of both circles $\sigma'$ and $\sigma$. Thus the path $w_i$ from $m_i^0$ to $m_i$ is obtained from the path $w_i'$ from $m_i^0$ to $m_i'$ by appending the segment $b$. We conclude that 
\[ \mathbf{d}(\varphi_a(\cS))-\mathbf{d}(\varphi_a(\cS)') =\mathbf{e}_b.\]
This proves the statement on the dimension vector  of the module.

The result now follows since the  linear maps $\varphi_\alpha$ of the quiver representation $M(\cS)$ are completely determined by the dimension vector and the position of the markers of the minimal state, see \cite[Section 5.3]{BMS1}.
\end{proof}

\begin{example}
We continue with Example~\ref{ex:flow}: \\
On the other hand, one can check that the state $\cS$ is obtained from the minimal state by the sequence of transpositions at the segments $8,18,10,19,9,17,4,7,16,8$. Therefore, as argued in the proof of Theorem~\ref{thm:KJ-state-gives-module}, the dimension vector of the state module $M(\cS)$ is the sum of the standard basis vectors $\mathbf{e}_i$ where $i$ runs through this sequence. Hence $\underline{\dim}\,M(\cS)= \mathbf{d}(\varphi_a(\cS)) $.
\end{example}

As an application, we obtain the following formula for the $F$-polynomial.
\begin{corollary} For every segment $a$ of the link diagram we have
\[F_{T(a)} =\sum_{\sigma=\varphi_a(\cS)} \mathbf{y}^{\mathbf{d}(\sigma)},\] 
where the sum is over all connected Kauffman-Jones states $\sigma.$
\end{corollary}
\begin{proof}
Since  $F_{T(a)}=\sum_{L\subset T(a)} \mathbf{y}^{\underline{\dim}\, L}$, this follows directly from Theorems~\ref{thm:bijection} and \ref{thm:KJ-state-gives-module}.
\end{proof}

\vskip1cm

%
\subsection{Spanning trees of the Tait graph}\label{sec:tait} 

Every checkerboard colored link diagram $D$ gives rise to a pair of dual Tait graphs $G,\overline{G}$ as we recall now.  

\begin{defn}\label{def:tait}
Let $D$ be a checkerboard colored link diagram. The {\em Tait graph $G$ of $D$} has as vertices $G_0$ the 
shaded regions 
of $D$, and two shaded regions $R,R'$ are joined by an edge labeled by the crossing point $x$ if $R$ and $R'$ are the two shaded regions at $x$. Thus the edges $G_1$ of $G$ are in bijection with the crossing points $D_0$ of $D$. 

The {\em dual Tait graph $\overline{G}$ of $T$} is defined in the same way but using the white regions for the vertices. 
\end{defn}

A \emph{spanning tree} $H$ of $G$ is a subgraph that has the same set of vertices as $G$ and is a tree. So $H$ is connected, without cycles, and $H_0=G_0$. If $H$ is a spanning tree for $G$, then $D_0\setminus H$ is the set of edges of a spanning tree $\overline{H}$ for $\overline {G}$. Then $\overline{H}$ is called the dual tree of $H$.

Every connected Kauffman-Jones state $\sigma$  gives rise to a subgraph $H$ of $G$ simply by connecting the regions in the interior of $\sigma$ (they are precisely the shaded regions by Lemma~\ref{lem smoothing}) according to the connectivity in $\sigma$. The graphs $H$ and $G$ have the same vertices. The graph $H$ is a deformation retract of the interior of $\sigma$. Since the interior of $\sigma $ is simply connected,  $H$ is simply connected (hence connected) and it follows that there are no cycles in $H$. Thus $H$ is a tree, and since it has the same vertices as $G$, it is a spanning tree for $G$. 

Conversely, every spanning tree $H$ of the Tait graph $G$ gives a unique Kauffman-Jones state simply by choosing the smoothing at each crossing point $x$ in accordance with the edge $x$ in $H$. 

Let us denote by $St(G)$ the set of spanning trees of the Tait graph associated to $D$. 
We summarize this discussion as follows.

\begin{lemma}\label{lem KJ Spanning trees}
There is a bijection between the connected Kauffman-Jones states of $D$ and the spanning trees of the Tait graph of $D$:
\begin{eqnarray}
St(G) \rightarrow J^{D,c}. 
\end{eqnarray}
\end{lemma}

In view of Theorem~\ref{thm:bijection}, we can reinterpret Lemma~\ref{lem KJ Spanning trees} in terms of the Kauffman-Alexander states. 

Let $\cS$ be a Kauffman-Alexander state of $D$ relative to a segment $a$. We define a subgraph $G(\cS)$ of $G$ as follows. The vertices of $G(\cS)$ are the regions in the interior of the circle $\sigma=\varphi_a(\cS)$. The edges of $G(\cS)$ are the crossing points $x$ such that the marker of the state $\cS$ at vertex $x$ lies in the interior of $\sigma$. 

We have the following result.
We obtain the following result which already appears in a remark on pages 55, 56 in the book~\cite{K83}. We include a proof for completeness.
As before, let $R_0$ be the unique shaded region incident with the segment $a$.

\begin{thm}\label{thm:spanningtree}
The map $ \psi_a: \cS\mapsto G(\cS)$ is a bijection from the set of Kauffman-Alexander states relative to the segment $a$ to the set of 
spanning trees of the Tait graph $G$ rooted at $R_0$. 
\end{thm}

\begin{proof}
To show that $G(\cS)$ is a tree, note first that $G(\cS)$ has no cycles, because a cycle of shaded regions would enclose a white region, but there are no white regions in the interior of $C$. Furthermore, $G(\cS)$ is connected, because the proof of Theorem~\ref{thm:bijection} gives a path from the region $R_0$ to any other region in $C$. 
Thus $G(\cS)$ is a tree 
with root $R_0$. 

Moreover, we see from Lemma~\ref{lem smoothing}, that the set of vertices of $G(\cS)$ is the same as the set of vertices of $G$. Thus $G(\cS)$ is a spanning tree of $G$, and the mapping in the theorem is well defined.

\vskip.5cm

We define an inverse map as follows. Let $H$ be a spanning tree of $G$. We need to define a marker in every region except for the regions incident to the segment $a$. For every shaded region $R_i$ there is a unique path $\xymatrix@C10pt{R_0\ar@{-}[r]^{x_1}&R_1\ar@{-}[r]&\cdots\ar@{-}[r]^{x_i}&R_i}$ from $R_0$ to $R_i$  in $H$. The region $R_0$ is incident to $a$ and does not get a marker. If  $R_i\ne R_0$, we place the marker in $R_i$ at the crossing point $x_i$. 
This defines a marker for every shaded region and no crossing point is used more than once. 

For the white regions, we proceed analogously using the dual spanning tree $\overline{H} $ of the dual Tait graph $\overline{G}$. Recall that the edges of $\overline {H}$ are precisely the crossing points of $L$ that do not appear as edges in $H$. In other words, $H_1\cup \overline{H}_1 =D_0$ and $H_1\cap \overline{H}_1 =\emptyset$. Let $\overline{R}_0$ be the unique white region incident to segment $a$. As for the shaded regions, for every white region $\overline{R}_i$ there is a unique path from $\overline{R_0}$ to $\overline {R}_i$, and we can use it to define the placement of the marker in $\overline {R}_i$ at the crossing point that leads to $\overline {R}_i$ in this path. 

This defines a marker for every crossing point and for every region other than $R_0,\overline{R_0}$. It therefore defines a Kauffman-Alexander state relative to the segment $a$. 
This construction is inverse to that of the map $G$ and this completes the proof of the theorem. 
\end{proof}

As a corollary we obtain a new proof of the following classical result due to Crowell,
~\cite{Crowell59}.

\begin{corollary}\label{cor determinant}
Let $L$ be an alternating link with alternating diagram $D$. Then the determinant of $L$  is equal to the number of spanning
trees of the Tait graph of $D$.
\end{corollary}
\begin{proof} According to Remark~\ref{rem det}, the determinant is equal to the number of Kauffman-Alexander states, and the latter is equal to the number of spanning trees by Theorem~\ref{thm:spanningtree}.
\end{proof}

\subsection{Construction of the minimal spanning tree}\label{sec:min-spanning-tree}

In the previous subsection, we gave a bijection between spanning trees of the Tait graph $G$ and Kauffman-Alexander states relative to a segment $a$. We now give an algorithmic construction of the spanning tree that corresponds to the minimal Kauffman state relative to segment $a$. We call this spanning tree the \emph{minimal spanning tree relative to segment $a$.} After choosing the root and the first edge, the algorithm is the well-known depth-first search algorithm. 

As before, let $G$ be the  Tait graph whose vertices are the shaded regions. We shall denote the vertices of $G$ by $R_0,R_1,R_2,\ldots$, where   $R_0$ is the unique shaded region incident to the segment $a$. $R_0$ will be the root of our tree. 
Dually, let $\overline{R}_0$ be the  white region incident to the segment $a$. 

\begin{figure}
\centering
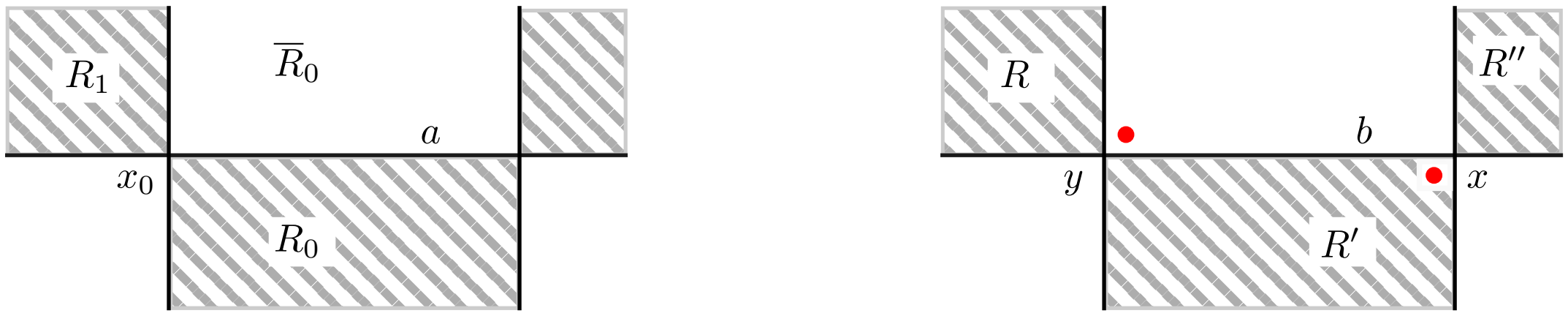
\caption{Definition of $x_0$ and $R_1$ (left); position of state markers at segment $b$ (right).}
\label{fig R0}
\end{figure}

Let  $x_0$ be the unique endpoint of the segment $a$ such that when traveling around $x_0$ in counterclockwise direction, we travel from $R_0$ across $a$ into $\overline{R}_0$, see the left picture in Figure~\ref{fig R0}. Furthermore, let $R_1$ be the shaded region at $x_0$ across from $R_0$. 
Now define $H_1$ to be the subtree of $G$ with vertex set $\{R_0,R_1\}$ and edge set $\{x_0\}$. We say that $H_1$ is obtained from $R_0$ by adding the edge-vertex pair $(x_0,R_1)$. 

Recursively, suppose we have constructed a sequence of vertex pairs 
$(x_0,R_1),\ldots, (x_{k-1}, R_k)$, with $k\ge 1$ such that the graph $H_k$ with  vertex set $\{R_0,R_1,\ldots, R_k\}$ and edge set $\{x_0,\ldots,x_{k-1}\}$ is a tree. Then let $\xymatrix@C15pt{R_k\ar@{-}[r]^{x_k}&R_{k+1}}$ be the first edge at $R_k$ in counterclockwise order from  $x_{k-1}$ such that the graph $H_{k+1}$ with  vertex set $\{R_0,R_1,\ldots, R_{k+1}\}$ and edge set $\{x_0,\ldots,x_{k}\}$ is a tree.

Note that it is possible that $x_{k+1}=x_k$. Indeed, this happens precisely when the addition of any other edge at $R_k$ will produce a cycle. This is also called backtracking.

This algorithm stops after a finite number of steps, say $m$ steps. We call the resulting tree $H_m$ the {\em minimal spanning tree relative to segment $a$}. Note that the first and last vertex are the same $R_0=R_m$. 

\smallskip
We now show that this is the right tree. 

\begin{thm}
\label{thm min tree}  Under the bijection in Theorem~\ref{thm:spanningtree}, the minimal spanning tree relative to a given segment  is mapped  to the minimal Kauffman-Alexander state relative to the same segment.
\end{thm}
\begin{proof}
Let $H=H_m$ be the minimal spanning tree constructed by the algorithm above,
and let $\mathcal{S}$ denote the Kauffman-Alexander state associated to $H$ under the bijection in Theorem~\ref{thm:spanningtree}.
By way of contradiction, assume that $\mathcal{S}$ is not the minimal state. Then there must exist a Kauffman transposition at some segment $b$ that changes the state $\mathcal{S}$ into a smaller state. Because of the definition of the order relation on the states (Definition~\ref{def:transposition}), this means that, in the state $\mathcal{S}$, the state markers at the segment $b$ are in the positions illustrated in the right picture in Figure~\ref{fig R0}. Without loss of generality, we may assume the shading is as in the figure. From the bijection in Theorem~\ref{thm:spanningtree}, it follows that the tree $H$ contains the edge $\xymatrix@C15pt{R''\ar@{-}[r]^x&R'}$, 
since the marker at $x$ lies in a shaded region, and that $H$ does not contain the edge $\xymatrix@C15pt{R'\ar@{-}[r]^y&R}$, since the marker at $y$ lies in a white region.

 Moreover, since the marker at $x$ lies in the region $R'$, the definition of the inverse map in the proof of Theorem~\ref{thm:spanningtree} shows that  the algorithm  reaches $R''$ before reaching $R'$.

Since there is a unique path between any two points in a tree, the unique path from $R''$ to $R'$ is via this single edge $x$. Thus there is a step in the algorithm that adds the edge $\xymatrix@C15pt{R''\ar@{-}[r]^x&R'}$  to the tree.
The next step in the algorithm then looks for a possible addition of an edge at $R'$ in counterclockwise order. The first edge to be considered is the edge $y$ connecting $R'$ to $R$ through the point $y$. By our assumption, this edge is not in $H$, which means that adding this edge $y$ would create a cycle. 

In particular, this implies that the vertex $R$ has been reached in the algorithm before the vertex $R'$. 
There are two options to consider: 

(a) First suppose that $R$ and $R'$ have a common ancestor  
$P$ in the tree $H$. This would mean that the algorithm reaches $P$ first, then $R$, 
from where it may continue for a few steps but eventually it will backtrack to $P$ 
and goes to $R'$ from there. 
However, this is impossible because, at the step when the algorithm is at $R$ the last time before backtracking towards $P$, the edge $\xymatrix@C15pt{R\ar@{-}[r]^y&R'}$ is available and would be chosen as it would not create a cycle since we have not reached $R'$ yet at this point.

(b) Now assume $R$ and $R'$ have no common ancestor. Then the unique path  from the root $R_0$ to $R'$ in $H$ is passing through $R$. Moreover, the edge $y$ from $R'$ to $R$ would produce a cycle. We can visualize this as in Figure~\ref{fig cycles}. 
There are two possibilities, depending on whether the root $R_0$ lies inside this cycle or outside.

\begin{figure}
\centering
\scalebox{0.8}{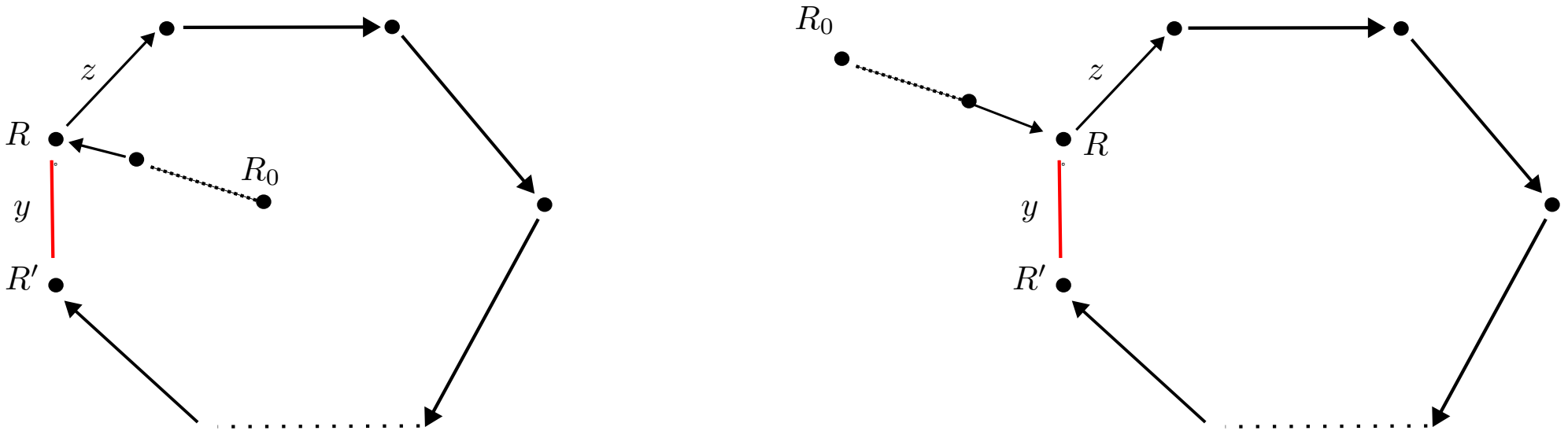}
\caption{Possible configurations of the tree $H$. The red edge with label $y$ would produce a cycle. On the left, the root $R_0$ lies in the interior of that cycle and on the right, it lies on the outside.}
\label{fig cycles}
\end{figure}

It is now easy to see that the picture on the right, where $R_0$ lies outside, is impossible. Indeed, the step after reaching the vertex $R$ would choose the edge $y$ over edge $z$ as the former is the first edge in the counterclockwise order. 
Thus we must have the situation shown in the picture on the left where the root $R_0$ lies in the interior of the cycle. We will show that this configuration leads to a contradiction.

Recall that $R_0$ is the unique shaded region incident to the segment $a$. Now consider the dual spanning tree $\overline{H}$ of the dual Tait graph $\overline{G}$. Its root $\overline{R}_0$ is the unique white region at segment $a$, and therefore it lies also in the interior of the cycle. The two trees $H,\overline{H}$ do not cross and are maximal. In particular, the crossing point $y$ that is forbidden as an edge in the tree $H$ must occur as an edge in the dual tree $\overline{H}$. We therefore have the local situation as shown in Figure~\ref{fig two trees}. The dual tree is shown in blue.
Notice that the direction of the edge $y$ in the dual tree is towards the vertex $\overline{R}'$ outside the cycle. However, this contradicts the position of the state marker at the point $y$: according to Theorem~\ref{thm:spanningtree}, it should be in the outside region $\overline{R}'$, not in the inside region $\overline{R}.$ This contradiction completes the proof.
\end{proof}

\begin{figure}
\centering
\scalebox{1}{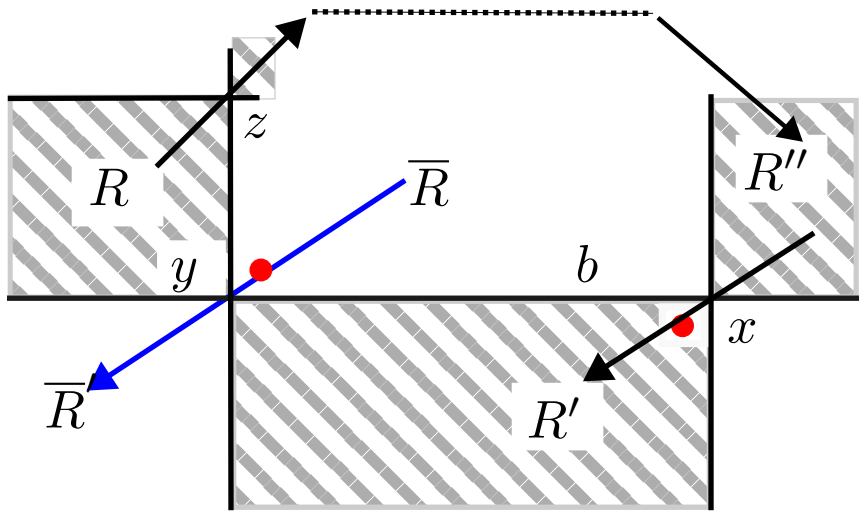}
\caption{ 
Local configuration at segment $b$. The tree $T$ is drawn in black and the dual tree $\overline{T}$ in blue.}
\label{fig two trees}
\end{figure}

%
\section{F-polynomial via angle weighted Tait graph}\label{sect 6}

Kauffman showed that the Alexander polynomial can be computed as a sum over all Kauffman-Alexander states relative to a chosen segment \cite{K83}, and that the Jones polynomial can be computed as a state sum over all Kauffman-Jones states 
\cite{K87-state}. 
Via our bijection of Theorem~\ref{thm:spanningtree}, we now also obtain a formula for the Alexander polynomial as a sum over all spanning trees.

\subsection{Angle weight function on the Tait graph}

The Tait graph $G$ has vertices corresponding to the shaded regions of the diagram $D$, and edges corresponding to the crossing points in $D$. We now add labels (near the vertices of $G$) corresponding to the segments in $D$. These labels are situated at the ``angles'' of $G$. Here an angle is a pair consisting of a vertex of $G$ and an adjacent region. Thus an angle of $G$ corresponds in $D$ to a pair of a shaded region (the vertex of $G$) together with an adjacent white region, hence to a segment of $D$.

\begin{defn} \label{def angle label} 
Let $B$ be a vertex of the Tait graph $G$ of the diagram $D$. 
The \emph{label $i$ of the angle} at $B$ in $G$ in the region bounded by the edges $x,y$ in $G$ is the label of the segment $i$ in $D$ that connects the crossing points $x,y$ and bounds the shaded region $B$ of $D$ between the two crossing points.
\end{defn}

\begin{figure}
\centering
\scalebox{0.9}{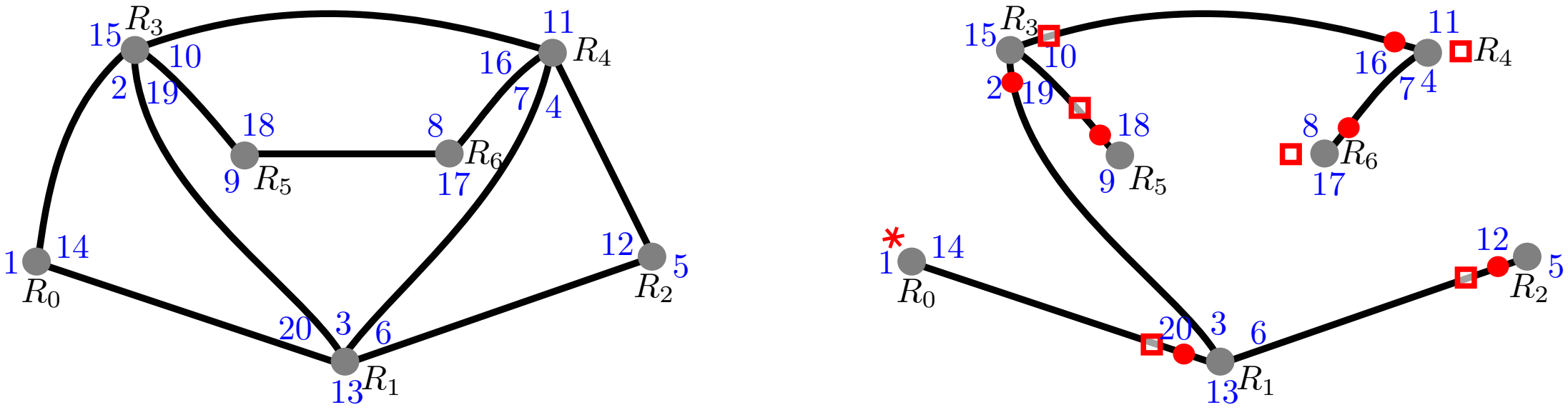}
\caption{ 
Angle weights in the Tait graph and a spanning tree with dots/squares.}
\label{fig angleweight}
\end{figure}

\begin{example}\label{ex:angles} In Figure~\ref{fig angleweight} (left hand),
we illustrate the notion of angles and their labels on the Tait graph $G$ of the link diagram of our running example (see the left hand of Figure~\ref{fig:flow-example} for its checkerboard coloring). Note that $G$ has seven vertices, the seven shaded regions of $D$, we call them 
$R_0,\dots, R_6$, the region $R_0$ is the one corresponding to the chosen segment $a=1$. 

\end{example}

Recall that the map $\mathcal{S}\mapsto G(\cS)$ of Theorem~\ref{thm:spanningtree} is a bijection from the set $\cA_a^D$ of Kauffman-Alexander states relative to the segment $a$ to the set of spanning trees of the Tait graph $G$. Since $G(\cS)$ is rooted, we can equip $G(\cS)$ with an orientation as follows. 
We choose the shaded region at segment $a$ to be its root, as before. 
The orientation is given by starting at $R_0$ and flowing towards every other leaf.
For a given Kauffman-Alexander state $\cS$, each of its markers in $D$ is a pair $(x,B)$ of a crossing point $x$ and an adjacent region $B$, and in the tree $G(\cS)$ the edge $x$ is oriented towards the region $B$. 
We now add these markers to the tree $G(\cS)$ by placing a red dot on the end of each oriented edge $x$.

We also indicate the positions of the minimal state markers (relative to $a$) on the tree $G(\cS)$ using red squares. Note that these squares are not necessarily on an edge of $G(\cS)$, since this tree does not contain all edges of $G$. However the position of each minimal marker is uniquely determined by the labels in the angles of the tree.
We will refer to the makers of the state $\cS$ on $G(\cS)$ as the \emph{current markers} in order to distinguish them from the minimal markers.

The  right picture of Figure~\ref{fig angleweight} shows this construction for the tree $G(\cS)$ for the Kauffman-Alexander state considered in Example~\ref{ex:flow} and Figure~\ref{fig:flow-example}. The minimal markers and the current markers coincide at the vertices $R_1, R_2$ and $R_5$.
\begin{defn}
Let $B$ be a vertex of the tree $G(\cS)$. We define the \emph{flow at $B$} to be the subset of the flow path that starts from the minimal marker at $B$ and ends at the current marker, going clockwise around the tree (see Definition~\ref{def:flow} for the definition of the flow).
\end{defn}

In other words, the flow at $B$ encloses the subtree of the oriented tree $G(\cS)$ of all paths starting at $B$ with initial edge between the minimal state and the current state in clockwise direction.
In the example in right picture in Figure~\ref{fig angleweight}, the flow at $R_6$ only encloses the angle labeled 8. The flow at $R_4$ encloses the angles labeled 4,7,17,8,16. The flow at $R_3$ encloses the angles labeled $10,18,9,19$. 
Compare with the flow paths of Example~\ref{ex:flow}.
\begin{defn}
Let $B$ be a vertex of $G(\cS)$. We write $\mathcal A(B)$ for the set of angles in the Tait graph along the flow at $B$. 
\end{defn}
\begin{defn}\label{def:weight} 
The \emph{(angle) weight $w_a(B)$ of $G(\cS)$ at the vertex $B$} is the product $\prod_{i \in \mathcal A(B)} y_i$, where $i$ runs over the angles in the Tait graph along the flow at $B$. 

The \emph{weight} $w_a(G(\cS))$
of the spanning tree $G(\cS)$ 
relative to the segment $a$ is the sum 
\[ 
w_a(G(\cS)) = \sum_B w_a(B) ,
\]
where $B$ runs over all vertices in $G(\cS)$. 
\end{defn}

Since this definition of the weight of the spanning tree adapts the one of the flow vector in Definition~\ref{def:flow} to the setting of the Tait graph, the following proposition is immediate.

\begin{prop}\label{prop dimweight}
The weight of the spanning tree $G(\cS)$ 
relative to the segment $a$ 
is equal to the flow vector of the connected Kauffman-Jones state $\varphi_a(\cS)$.
\end{prop}

The following result computes the $F$-polynomial of the modules $T(a)$ as a weighted sum over all spanning trees.

\begin{thm}\label{thm Fpolytree}
For every segment $a$ of $D$, the $F$-polynomial of the module $T(a)$ is equal to 
\[ F_{T(a)} = \sum_{H \in St(G)} w_a(H),\]
where the sum is over all spanning trees of the Tait graph.
\end{thm}

\begin{proof}
From \cite{BMS1} we know that $F_{T(a)}=\sum_{\cS\in \cA_a^D} \mathbf{y}^{\underline{\dim}\,M(\cS)}$, where the sum is over the set $\cA_a^D$ of Kauffman-Alexander states relative to $a$, and $\underline{\dim}\,M(\cS)$ is the dimension vector of the state module $M(\cS)$.
Theorem~\ref{thm:spanningtree} yields a bijection $\cS\mapsto G(\cS)$ from $\cA_a^D$ to the set of spanning trees of the Tait graph relative to $a$. Moreover, Theorem~\ref{thm:KJ-state-gives-module} together with Proposition~\ref{prop dimweight}
yields $\underline{\dim}\,M(\cS) =w_a(G(\cS))$.
\end{proof}
 This provides a purely combinatorial model for the F-polynomial, described via the weighted trees of the Tait graph. 
%
\section{The Alexander polynomial from the spanning trees of the Tait graph}\label{sect 7}

In this section, we show how to compute the Alexander polynomial of the 
prime link $L$ directly from  the spanning trees of its Tait graph, via angle weights on the Tait graph.
We use the following specialization defined in \cite{BMS1}. 
\begin{equation}
\label{specialization0}
y_j=\left\{
\begin{array}
 {ll}
 -t &\textup{if segment $j$ runs from an undercrossing to an overcrossing;}\\  
 -t^{-1} &\textup{if segment $j$ runs from an overcrossing to an undercrossing;}\\
 -1 &\textup{if segment $j$ connects two overcrossings or two undercrossings.} \\\end{array}
 \right.
\end{equation}
 We denote by $\theta_\Delta$ this specialisation of coefficients. This specialisation leads to the Alexander polynomial as follows.
\begin{thm}[\cite{BMS1}]
\[ 
F_{T(a)}\mid_{\theta_\Delta}= \Delta_K(t). 
\]
\end{thm}
Using our connection to the spannning trees of the Tait graph, we obtain the following model for the Alexander polynomial. 
\begin{corollary}\label{cor Alexpol1} Let $L$ be an oriented prime link with diagram $D$. For every segment $a$ of $D$, the Alexander polynomial of $L$ is equal to  the specialization of 
\[ \Delta_L=\sum_{H \in St(G)} { w_a}(H)\mid_{\theta_\Delta} \] where $\theta_\Delta$ is the specialisation from equation (\ref{specialization0}).
\end{corollary}

%
\subsection{ Twisted angle weight model for the Alexander polynomial for any prime link}\label{subsect 71}
We now describe how to compute the Alexander polynomial directly from the Tait graph $G$ without passing through the $F$-polynomial. 
To do so, we define
the \emph{integral weight} of an angle $j$ in the Tait graph as
\begin{equation}
\label{specialization2}
w_{a,\mathbb Z}(j)=\left\{
\begin{array}
 {ll}
 1 &\textup{if segment $j$ runs from an undercrossing to an overcrossing in $D$;}\\  
 -1 &\textup{if segment $j$ runs from an overcrossing to an undercrossing in $D$;}\\
 0 &\textup{if segment $j$ connects two overcrossings or two undercrossings in $D$.} \\\end{array}
 \right.
\end{equation}
{\begin{equation}
l(j)=\left\{
\begin{array}
 {ll}
 1 &\textup{if segment $j$ connects two overcrossings or two undercrossings in $D$}\\
 0 &\textup{otherwise}. 
 \\\end{array}
 \right.
\end{equation}}
\begin{defn}\label{def integral angle weight} Let $H$ be a spanning of the Tait graph.  
The \emph{integral angle weight} $w_{a,\mathbb{Z}} (B)$ relative to $a$ at the vertex $B$ of $H$ is the sum $\sum_j  w_{a,\mathbb{Z}}(j)$, where $j$ runs over the angles in the Tait graph along the flow at $B$. The \emph{integral angle weight} relative to $a$  of the spanning tree $H$ is the sum $w_{a,\mathbb{Z}}(H)=\sum_B w_{a,\mathbb{Z}}(B)$, where $B$ runs over all vertices in $H$.

The \emph{sign weight at a vertex} $B$ is $l(B)=\sum_j l(j),$ where $j$ runs over the angles in the Tait graph along the flow at $B$. Also, we define the 
\emph{sign weight of our tree} $H$ to be 
$l(H)=\sum_B l(B)$, where $B$ runs over all vertices in $H$.

 We call the \emph{twisted weight at a vertex} $B$ the pair $(l(B), w_{a,\mathbb{Z}}(B))$ and the \emph{twisted weight of our tree} $H$ to be the 
pair
$(l(H), w_{a,\mathbb{Z}}(H))$.
\end{defn}

\begin{figure}
\includegraphics[scale=.9]{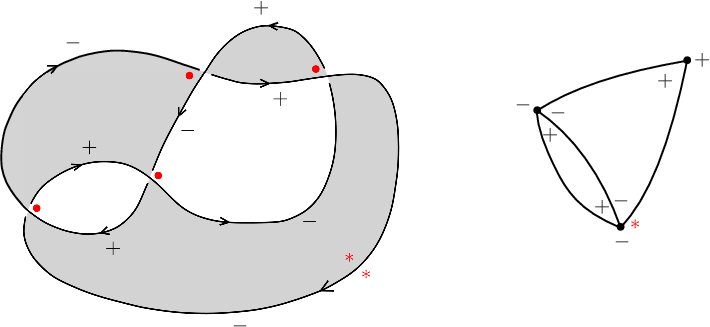}
\caption{Integral angle weights for figure eight knot and its Tait graph, writing $\pm$ for $\pm 1$.}
\label{fig:weight-alexander}
\end{figure}

\begin{figure}
\includegraphics[scale=.8]{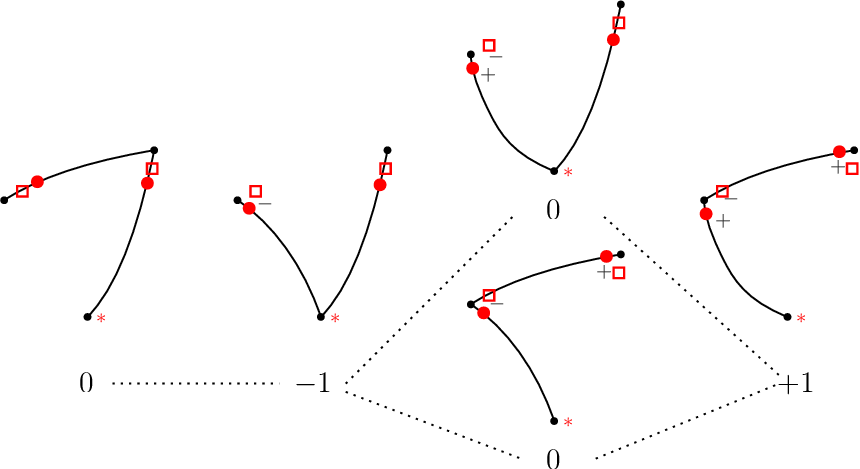}
\caption{All spanning trees of the figure eight knot with their integral angle weights, writing $\pm$ for $\pm 1$.}
\label{fig:weights-trees}
\end{figure}

\begin{figure}
\includegraphics[scale=.9]{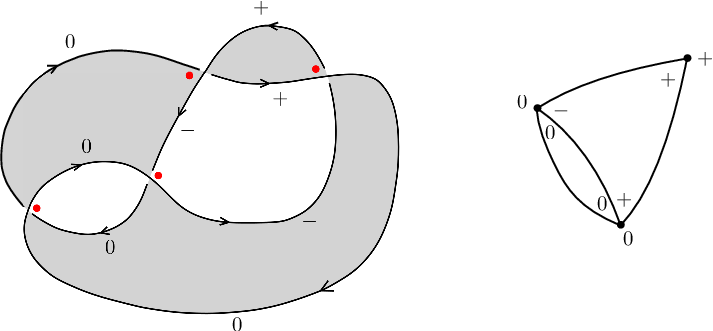}
\caption{Integral angle weights for unknot and its Tait graph (writing $-,0,+$ for $-1,0,1$).}
\label{fig:weight-alex-unknot}
\end{figure}

\begin{figure}
\includegraphics[scale=.8]{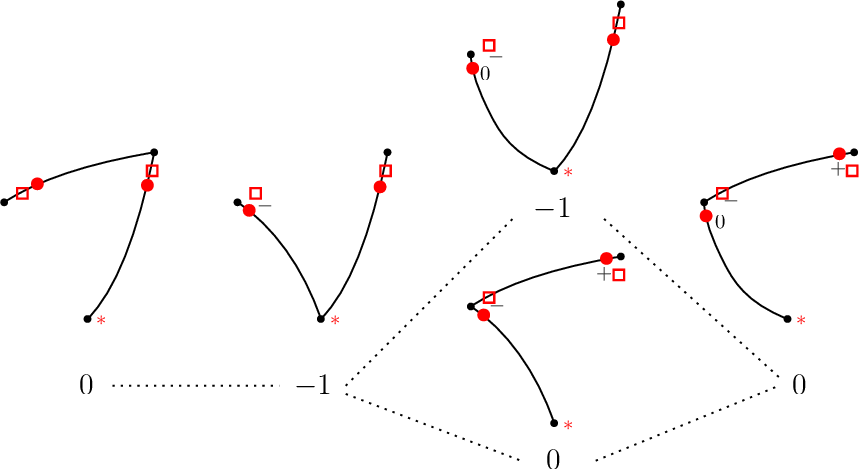}
\caption{All spanning trees of the unknot with their integral angle weights. (writing $-,0,+$ for $-1,0,1$)}
\label{fig:weights-trees-unknot}
\end{figure}

\begin{thm}\label{thm:alexander-poly}
Let $L$ be an oriented prime link with diagram $D$. For every segment $a$ of $D$, the Alexander polynomial of $L$ is
\[\Delta_L(t)=\sum_{H \in St(G)} (-1)^{l(H)} (-t)^{w_{a,\mathbb{Z}}(H)}
\]
where the sum is over all spanning trees $H$ of the Tait graph.
\end{thm}
\begin{proof}

Let us start with the model from Corollary \ref{cor Alexpol1}, which gives 
\begin{equation}\label{Alex1}
\Delta_L(t)\quad =\quad \sum_{H \in St(G)} { w_a}(H)\mid_{\theta_\Delta}\quad =\quad   
\sum_{H \in St(G)} {\prod_{B \text{ vertex in H}} {w_a(B)}\mid_{\theta_\Delta}}
\end{equation}
where $\theta_\Delta$ is the spezialisation (\ref{specialization0}). 
Let us fix $H$ and a vertex $B$ in this tree. We recall the definition of the angle weight at this vertex:
\[
\begin{aligned}
w_a(B)= \prod_{i \in \mathcal A(B)} y_i 
\end{aligned}
\] 
From the two relations from above, we obtain:
\begin{equation}\label{W}
    w_a(B)\mid_{\theta_\Delta}= \prod_{i \in \mathcal A(B)} (-1)^{l(B)} (-t)^{w_{a,\mathbb{Z}}(B)}.
\end{equation}

Combining the previous relations \eqref{Alex1} and \eqref{W} we obtain the angle-weight formula for the Alexander polynomial
 \[\Delta_L(t)=\sum_{H \in St(G)} (-1)^{l(H)} (-t)^{w_{a,\mathbb{Z}}(H)}
\]
and conclude the proof of the statement.
 \end{proof}

 The proof of this result shows more information, as it identifies the structure of the posets used in the above models. This shows that the bijection from Theorem \ref{thm:spanningtree} leads to an isomorphism of weighted posets, as follows. 

\begin{thm}\label{thm kw}
For any prime link diagram $D$ and any choice of a segment $a$, the bijection $\psi_a$ 
of Theorem~\ref{thm:spanningtree} is a weight preserving isomorphism from the poset of Kauffman-Alexander states with  Kauffman weights  $w_K$ to the
 poset of spanning trees of the Tait graph with twisted angle weights:
 {
 \[
\begin{array}{rcl}
\psi_a:  (\cA_a^D, w_K) &\longrightarrow& (St(G),  (l,w_{a,\mathbb{Z}}))\\
\cS&\longmapsto& G(\cS).
 \end{array}
\]
}
\end{thm}

\subsection{Recovering Crowell's model for Alexander polynomial for alternating links}
In the case of an alternating diagram, we remark that the sign weight $l$ is always equal to $1$, so Theorems \ref{thm:alexander-poly} and \ref{thm kw} lead to the following two results.
\begin{thm}\label{thm:alexander-poly-altern}
Let $L$ be an oriented alternating link with diagram $D$. For every segment $a$ of $D$, the Alexander polynomial of $L$ is
\[\Delta_L(t)=\sum_{H \in St(G)} (-t)^{w_{a,\mathbb{Z}}(H)}
\]
where the sum is over all spanning trees $H$ of the Tait graph.
\end{thm}

At the level of weighted posets we obtain the following.
\begin{thm}\label{thm kw alt}
For the case of alternating link diagrams, we obtain that the poset of Kauffman-Alexander states with the Kauffman weights (which we denote by $w_K$) is isomorphic with the poset of spanning trees of the Tait graph with the integral  angle weights:
\begin{equation}
\begin{aligned}
&\psi_a: (\cA_a^D, w_K) \rightarrow (St(G),  w_{a,\mathbb{Z}})\\
&\psi_a(\cS)= G(\cS).
 \end{aligned}
\end{equation}
\end{thm}
\begin{proof}
As mentioned above, in this case of an alternating diagram we have trivial sign weights, so the twisted angle weights $(l,w_{a,\mathbb{Z}})$ become just the integral angle weights $w_{a,\mathbb{Z}}$ and the isomorphism from the statement follows from Theorem \ref{thm kw}.
\end{proof}
We will show in Section~\ref{sec:Crowell-trees} that this is equivalent to a well-known formula due to Crowell \cite{Crowell59}, where the Alexander polynomial is obtained as a weighted sum of spanning trees of a $4$-valent graph obtained from the knot diagram. 

\begin{example}
We illustrate how to obtain the Alexander polynomial on two examples. 
\begin{enumerate}
\item Figure~\ref{fig:weight-alexander} shows a diagram for the figure eight knot $4_1$ and its Tait graph, with the angle weights. The starred regions are at the lowest edge in the picture. In Figure~\ref{fig:weights-trees}, we show the spanning trees with their angle weight and the total weight below each tree. In total, we obtain as the Alexander polynomial 
\[
\Delta(4_1)=
t^0 - t^{-1} + 2 t^0 -t = -t^{-1} +3 - t
\]
\item 
We change a single crossing in the diagram for $4_1$ and obtain the unknot $0_1$, see left hand of Figure~\ref{fig:weight-alex-unknot}. We choose the same starred regions. Here, the Tait graph also has $0$s as angle weights, see the right hand of the figure. 
Figure~\ref{fig:weights-trees-unknot} 
shows the spanning trees with their angle weights and the total weights for each tree. We obtain 
\[
\Delta(0_1)=t^0 - t^{-1} + (t^{-1} + t^0) - t^0 = 1
\]
\end{enumerate}
\end{example}

\section{New poset structure on spanning trees of the Tait graph -- inosculation pairs}\label{sec:Crowell-trees} 

\subsection{Crowell's model for the Alexander polynomial of alternating links}
Given an alternating link diagram $D$ with $n$ crossing points, Crowell defines an oriented graph $\vec{D}$ whose vertices are the crossing points of $D$ and whose arrows are the segments of $D$ oriented towards the undercrossing. Let $x$ be a crossing point and let $Tr(x)$ be the set of all oriented rooted spanning trees of $\vec{D}$ with root $x$. This means that for every $C\in Tr(x)$ and every vertex $y$ in $\vec D$, there is unique oriented path from $x$ to $y$ in $C$. 

Crowell assigns to every arrow $e$ of $\vec{D}$ a weight $c(e)$ called ``Crowell weight'' in the following way.

\begin{figure}
\centering
\includegraphics[scale=.8]{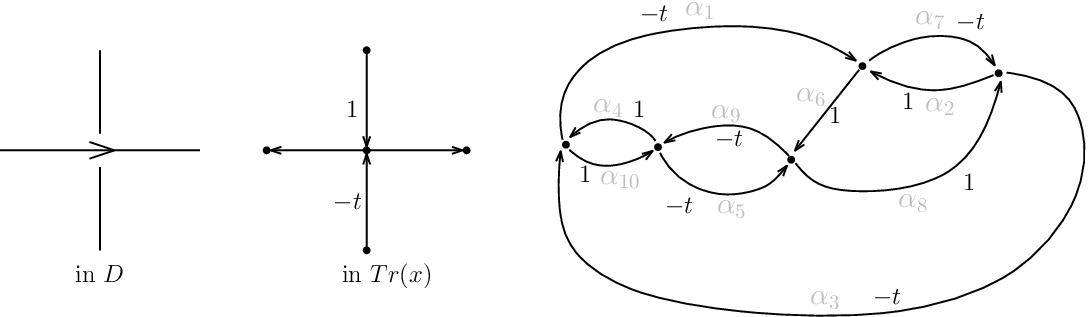}
\caption{Weight convention and the corresponding weights on an example $\vec D$.}
\label{fig:crowell-weight}
\end{figure}

\begin{defn}\label{defn cw}  
Fix an orientation for $D$. We place any overcrossing edge in the diagram $D$ horizontally such that its orientation is going from left to the right, then in $\vec D$ we assign $+1$ to the incoming arrow in the upper half plane and $-t$ to the incoming arrow belonging to the lower half plane. 
See Figure~\ref{fig:crowell-weight}.

Also, we define the  
\emph{Crowell weight of a tree} $T \in Tr(x)$ to be 
$$w_C(T)=\prod_{e} c(e)$$ where $e$ runs over all edges in $T$.
\end{defn}

In 1959, Crowell obtained the following formula for the Alexander polynomial of alternating links.
\begin{thm} \label{ThmCrow} \cite[Theorem 2.12]{Crowell59} The Alexander polynomial of an alternating link $L$ represented by an alternating diagram $D$ is given by the following weighted sum along rooted trees:

$$\Delta_L(t)=\sum_{T\in Tr(x)} w_C(T)$$ where the weight $c(e)$ is either $1$ or $-t$ depending on the orientation of the strands in $D$. 
\end{thm}


We include the oriented link diagram in Figure~\ref{fig:link-Crowell} to illustrate the results of this section. 

\subsection{Oriented rooted spanning trees}

\begin{figure}
\includegraphics[scale=.64]{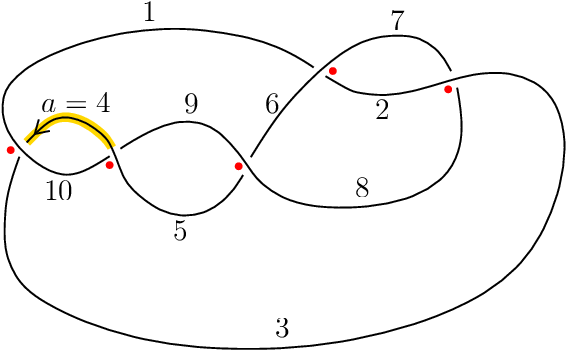}
\hskip.3cm
\includegraphics[scale=.64]{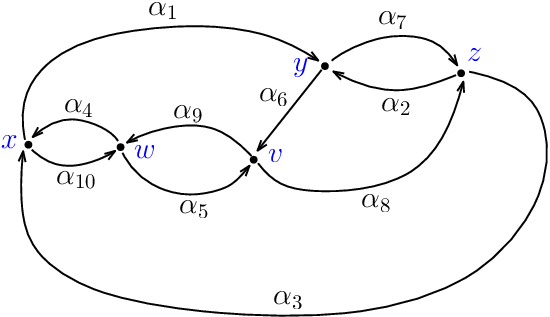}
\caption{An oriented link diagram $D$ with a Kauffman-Alexander state and the Crowell graph 
$\vec{D}$.}
\label{fig:link-Crowell}
\end{figure}

\begin{example}\label{ex:crowell-trees}
We consider the alternating link diagram $D$ on the left in Figure~\ref{fig:link-Crowell}, with $n=5$. Its Crowell graph $\vec{D}$ is on the right hand. We write $\alpha_i$ for the arrow corresponding to segment $i$ of $D$. 
\end{example}

\begin{lemma}
\label{lem Crowell}
The orientation on $\vec D$ induces an orientation on every Kauffman-Jones state.  
\end{lemma}
\begin{proof}
It follows directly from the definition of the orientation of $\vec D$ that every smoothing connects an incoming segment with an outgoing segment. Thus every connected component of the Kauffman-Jones state corresponds to an orientated cycle in $\vec D$.
\end{proof}

\begin{figure}
\includegraphics[scale=.64]{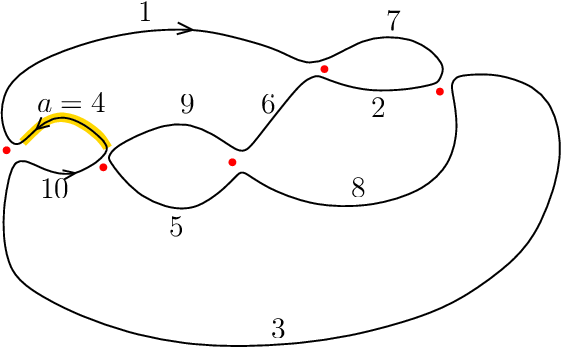}
\hskip.3cm
\includegraphics[scale=.64]{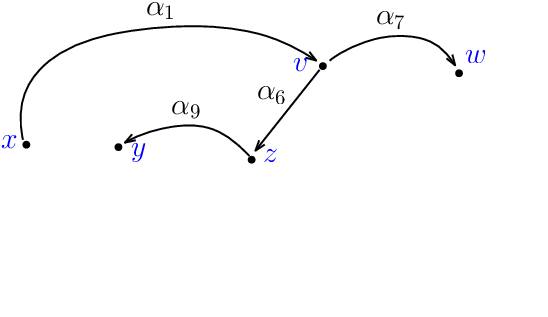}
\caption{The oriented Kauffman-Jones state of the Kauffman-Alexander state from Figure~\ref{fig:link-Crowell} and its tree.}
\label{fig:KJ-oriented}
\end{figure}

Let $a$ be a segment of $D$ that is undercrossing at $x$. In other words $a$ is an arrow in $\vec D$ with target $x$. 
For a connected Kauffman-Jones state $\sigma$, denote by $\sigma_a^+$ the oriented cycle from $x$ to $x$ in $\vec D$ given by following $\sigma$ starting with the segment after $a$ and ending with $a$. It uses all $2n$ arrows. 
We define $\chi_a(\sigma)$ to be the set of arrows constructed recursively as follows. If $\sigma_a^+=\alpha_1\alpha_2\cdots\alpha_{2n}$, let $\chi_a(\alpha_1)=\alpha_1$, and for all $k>1$, let 
 \[ \chi_a(\alpha_1\alpha_2\cdots\alpha_{k}) =\left\{ 
 \begin{array}{ll}
\chi_a(\alpha_1\alpha_2\cdots\alpha_{k-1})\cup \{\alpha_k\} &\textup{if this set does not have a cycle;}\\
\chi_a(\alpha_1\alpha_2\cdots\alpha_{k-1}) &\textup{otherwise.}\\
\end{array}\right.\]
Then $\chi_a(\sigma)=\chi_a(\alpha_1\alpha_2\cdots\alpha_{2n})$. 
(See Example~\ref{ex:crowell-tree-x} for an illustration). 

Roughly speaking,  $\chi_a(\sigma)$ consists of the first $n-1$ arrows that do not create a cycle in the path $\sigma_a^+$.

\begin{example}\label{ex:crowell-tree-x}
We continue with Example~\ref{ex:crowell-trees}, considering the oriented Kauffman-Jones state on the left hand of Figure~\ref{fig:KJ-oriented}, for the segment $a=4$. Then $\sigma_a^+$ is given by the arrows 
\[
\alpha_1,\alpha_7,\alpha_2,
\alpha_6,\alpha_9,\alpha_5,
\alpha_8,\alpha_3,\alpha_{10},
\alpha_4
\] 
in 
that order (starting and ending with $x$). 
One checks that $\chi_a(\sigma)=\{\alpha_1,\alpha_7,\alpha_6,\alpha_9\}$, the right hand side of Figure~\ref{fig:KJ-oriented} shows the corresponding tree with root in $x$. 
\end{example} 

\begin{lemma}\label{lem Trx 1}
Every vertex in $C$ except $x$ has exactly one incoming arrow in $C$.
\end{lemma}

\begin{proof} Let $v\ne x$ be a vertex in $C$.
Existence of an incoming arrow holds because $C\in Tr(x)$ contains a unique path from $x$ to $v$. Uniqueness holds because every path in $C$ is a subpath of a path starting at $x$, so having two incoming arrows at $v$ would imply that there are two paths from $x$ to $v$ in $C$. This is impossible since $C\in Tr(x)$.
\end{proof}

\begin{prop}
 \label{prop crowell bijection}
The map $\chi_a$ is a bijection \[\chi_a : \{ \textup{connected Kauffman-Jones states}\}  \longrightarrow  Tr(x),\] 

\end{prop}
\begin{proof}
To show that $\chi_a $ is well defined,  we must show that for every vertex $y$ in $\vec D$, there is a unique path from $x$ to $y$ in  $\chi_a(\sigma)$. The initial subcurve of $\sigma$ from $x$ to the first occurrence of $y$ gives rise to a path from $x$ to $y$ in $\chi_a(\sigma)$. Uniqueness follows directly from the condition that the arrows in $\chi_a(\sigma)$ do not form a cycle. 

Next we show that $\chi_a$ is injective. Recall that $\sigma$ passes through every crossing point exactly twice. Assume $\chi_a(\sigma)=\chi_a(\sigma')$ and $\sigma \ne \sigma'$. Since the first arrow in $\chi_a(\sigma)$ is the segment after $a$ in $\sigma_a^+$, the smoothing at the starting point $x$ must be the same for both $\sigma $ and $\sigma'$. Let $y$ be the first point along $\sigma$ where the smoothing is different in $\sigma$ and $\sigma'$. Denote by  $\sigma_{xy},\sigma_{xy}'$ the initial subcurves of $\sigma, \sigma'$, respectively,  from the starting point $x$ to the first occurrence of $y$. Thus $\sigma_{xy}=\sigma_{xy}'$. Similarly,
let $\sigma_y,\sigma'_y$ be the subcurves  from the first occurrence of $y$ to the second. 
Since $\sigma_{xy}$ and $\sigma'_{xy}$ reach the point $y$ via the same arrow then both $\sigma_y$ and $\sigma'_y$ reach the point $y$ via the unique other incoming arrow at $y$. Thus there exists a point different from $y$, where $\sigma_y$ and $\sigma'_y$ meet. Let $z$ be the first such point, and let $\sigma_{yz},\sigma'_{yz}$ the corresponding subpaths of $\sigma_{y},\sigma'_{y}$, respectively. Let $\gamma$ be the last arrow in $\sigma_{yz}$ and $\gamma'$ the last arrow in $\sigma'_{yz}$. The minimality of $z$ implies $\gamma\ne \gamma'$. Furthermore, this is the first time the paths $\sigma_{yz}$ and $\sigma'_{yz}$ reach the point $z$, again because of the minimality of $z$. Moreover, the path $\sigma_{xy}=\sigma'_{xy}$ does not pass through $z$, because if it did, then it would be via one of the two arrows $\gamma,\gamma'$, but then $\sigma$ or $\sigma'$ would use that arrow twice, a contradiction. 
Thus $\sigma$ reaches $z$ for the first time via the arrow $\gamma$, and hence $\gamma\in \chi_a(\sigma)$. Similarly, $\sigma'$ reaches $z$ for the first time via the arrow $\gamma'$, and hence $\gamma'\in \chi_a(\sigma')$. But then Lemma~\ref{lem Trx 1} implies that $\chi_a(\sigma)\ne \chi_a(\sigma')$, a contradiction. 


To complete the proof it suffices to show that the two sets in the statement have the same cardinality. Recall that our link diagram is alternating. For the connected Kauffman-Jones states, we have shown in Theorem~\ref{thm b} that this cardinality is equal to the determinant of the link $\det(L)$. By definition, $\det D$ is the evaluation of the Alexander polynomial at $t=-1$. On the other hand,  Theorem~\ref{ThmCrow} 
states that the Alexander polynomial is $\sum_{T\in Tr(x)} \prod_{e\in T} c(e)$, where the weight $c(e)$ is either $1$ or $-t$ depending on the orientation of the strands in $D$. Evaluating at $t=-1$ gives $c(e)=1$ for all $e$ and we get $\det D= \sum_{T\in Tr(x)} \prod_{e\in T} 1=|Tr(x)|.$ 
\end{proof}

The following result follows immediately using Theorem~\ref{thm:spanningtree}.
\begin{corollary}
\label{cor Crowell} Let $D$ be an alternating link diagram.
There is a bijection between the set $St(G)$ of spanning trees of the Tait graph of $D$, 
and the set $Tr(x)$ of oriented rooted spanning trees of Crowell's oriented diagram $\vec D$.
\end{corollary}

\begin{remark}\label{rem:generalize-Crowell}
Recall that our Theorem~\ref{thm:alexander-poly} realizes the Alexander polynomial of an arbitrary link (alternating or not) as a sum over all spanning trees of the Tait graph. By the corollary, our parametrization is in bijection with the parametrization Crowell had used in 1959 for alternating links only. 

We will prove in section \ref{sec: posetstruct} that in this sense, Theorem~\ref{thm:alexander-poly} generalizes Crowell's theorem to arbitrary links.
\end{remark}

%
\subsection{The dual construction of oriented corooted spanning trees} 
The rooted trees in Proposition~\ref{prop crowell bijection} are obtained by following the connected Kauffman-Jones state $\sigma$ in the orientation given by Crowell's graph $\vec D$ (avoiding cycles along the way). 
If we use the opposite orientation, we obtain a dual construction of corooted oriented spanning trees.

Let $w$ be a crossing point of $D$ and let  $\overline{Tr}(w)$ be the set of all \emph{oriented corooted spanning trees} of $\vec D$ with coroot $w$. This means that an element $\overline{C}\in \overline{Tr}(w)$ has the property that for  every vertex $v$ in $\vec D$, there is a unique oriented path from $v$ to $w$ in $\overline{C}$. Thus the arrows are oriented towards the co-root $w$. Since the orientation in $\vec D$ is determined by the over/under crossing information in $D$, the set $\overline{Tr}(w) $ is the same as the set $Tr(w)$ for the mirror of the diagram $D$. In particular, each of the statements obtained above for $Tr(x)$ is easily translated into a valid statement for $\overline{Tr}(w)$.

Now let $a$ be a segment in $D$ joining the crossing points $x$ and $w$ such that the corresponding arrow in $\vec D$ is $a: w\to x$. To formulate the dual of  Proposition~\ref{prop crowell bijection}, we use the following notation.
For a connected Kauffman-Jones state $\sigma$, denote by $\sigma_a^-$ the co-oriented cycle from $w$ to $w$ in $\vec D$ given by following $\sigma$ in the reverse orientation starting with the segment before $a$. Note that $\sigma_a^-$ is not equal to the path $\sigma_a^+$ in reverse direction. The former is a cycle at $w$ and the latter is a cycle at $x$. Dual to the definition of $\chi_a(\sigma)$, we define $\overline\chi_a(\sigma)$ to be the set of the first $n-1$ arrows  in  $\sigma_a^-$  that do not create a cycle.
The following result is the dual of Proposition~\ref{prop crowell bijection}.

\begin{prop}
 \label{prop crowell bijection2}
The map $\overline{\chi}_a$ is a bijection \[\overline\chi_a : \{ \textup{connected Kauffman-Jones states}\}  \longrightarrow  \overline{Tr}(w),\] 
\end{prop}

\subsection{Poset structure on Crowell's tree model via inosculation pairs} \label{ss: poset Crowell}
Combining Propositions~\ref{prop crowell bijection} and \ref{prop crowell bijection2} naturally bring us to a pair of trees $(\chi_a(\sigma),\overline\chi_a(\sigma))$ obtained from the same Kauffman-Jones state $\sigma$. The two trees may share arrows, and hence we call the pair an {\em inosculation pair}\footnote{
Inosculation; natural phenomenon in which trunks, branches or roots of two trees grow together.}. In this subsection, we introduce a poset structure on inosculation pairs. In the next subsection, we will show that it is isomorphic to the poset structure of Kauffman-Alexander states.

With the notation of the previous subsection, let $D$ be an alternating diagram and $C\in Tr(x)$ be an oriented rooted spanning tree of $\vec D$. 
For every vertex $v\ne x$, let $\tau_v C$ be the graph obtained from $C$ by replacing the unique incoming arrow $\alpha $ at $v$ by the unique other incoming arrow $\alpha'$. 
Let $u$ denote the starting point of $\alpha'$. If $u$ is a successor of $v$ in $C$, then $\tau_v C$ contains a cycle $\xymatrix{v\ar@{~>}[r] &u\ar[r]^{\alpha'}& v}$. 
Now assume that   there is no path from $v$ to $u$ in $C$. This implies that  $\tau_vC$ does not contain a cycle. Indeed, if there were a cycle, then the facts that $C$ is an oriented tree rooted in $x$ and $u$ is not a successor of $v$ in $C$ show that this cycle must be of the form $p\alpha' \overline q$, where $p$ is a path from $x$ to  $u$ and $q$ is a path from $x$ to $v$ (here $\overline q$ denotes the path $q$ in reverse order). By Lemma~\ref{lem Trx 1}, the last arrow of the path $q$ must be $\alpha$, which shows that the cycle $p\alpha' q$ is not in $\tau_v C$.

This leads to the following definition.

\begin{defn}
\label{def Crowell transposition}
Let $C$ be in $Tr(x)$, 
$v\ne x$ a vertex of $C$ and $\alpha$ the unique arrow of $C$ ending in $v$. Denote by $\alpha': u\to v$ the unique other arrow ending at $v$ in $\vec D$. If $u$ is not a successor of $v$ in $C$ then the \emph{transposition at $v$} 
\[\tau_v : Tr(x)\longrightarrow Tr(x)\] 
is the map that sends $C$ to $\tau_v C=(C\setminus \{\alpha\})\cup \{\alpha'\}$. 
\end{defn}

\begin{remark}
The condition that $u$ is not a successor of $v$ trivially holds when $v$ is a leaf. However, this is not equivalent. 
\end{remark}

\begin{defn} Let $a$ be a segment of $D$ that is undercrossing at the crossing point $x$. For every vertex $y$ in $\vec D$, we define the following total order on the set of all paths from $x$ to $y$ relative to $a$. Let $p=\beta_1\beta_2\cdots\beta_s$ and $p'=\beta'_1\beta'_2\cdots\beta'_t$ be two paths from $x$ to $y$, where the $\beta_j,\beta'_j$ are arrows in $\vec D$.
Let $i$ be the unique non-negative integer such that $\beta_k=\beta_k'$ for each $1\le k\le i$, and $\beta_{i+1}\ne\beta_{i+1}'$. Let $v$ be the common starting point of $\beta_{i+1}$ and $\beta_{i+1}'$. Note that if $i=0$ then $v=x$. In this case, we set $\beta_{0}= a$. 

Then we define $p<p'$ if the subpath $\beta_i\beta_{i+1}$ of $p$ turns right at $v$ and the subpath $\beta_i\beta_{i+1}'$ of $p'$ turns left at $v$. 
\end{defn}

\begin{example}
For the diagram shown in Figure \ref{fig:link-Crowell} we have the following order on paths starting at $x$ (writing $i$ for $\alpha_i$).
\[\begin{array}{ll}
\textup{paths from $x$ to $y$:} & 1 \ <\  10\ 5\ 8\ 2\\
\textup{paths from $x$ to $z$:} & 1\ 6\ 8 \ <\  1\ 7 \ <\  10\ 5\ 8\\
\textup{paths from $x$ to $v$:} & 1\ 6 \ <\  10\ 5\\
\textup{paths from $x$ to $w$:} & 1\ 6\ 9 \ <\  10\\
\end{array}\]
\end{example}

\begin{figure}
\centering
\includegraphics[scale=.85]{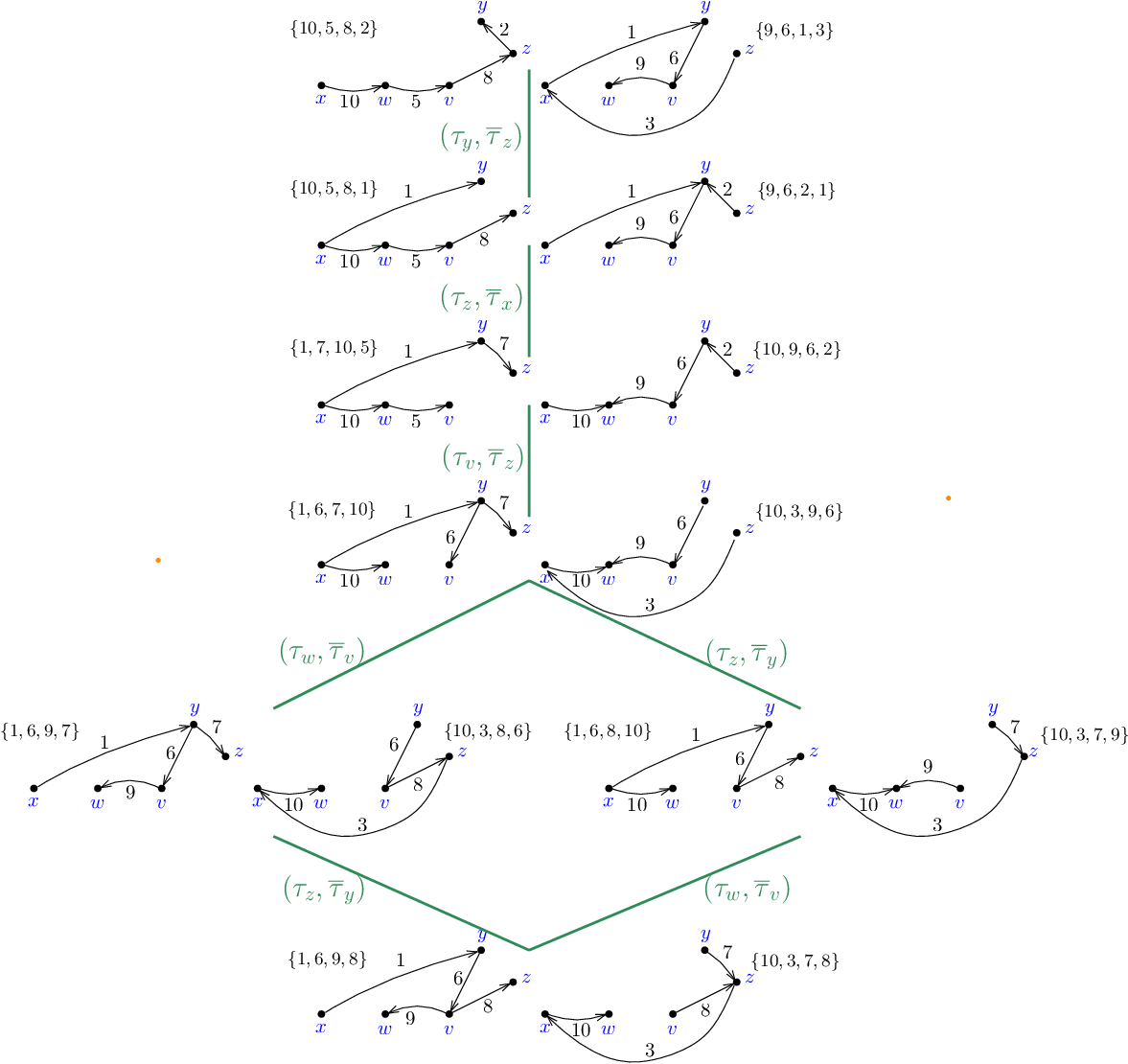}
\caption{The poset of the inosculation pairs $(Tr(x),\overline{Tr}(w))$ of 
(co-)rooted trees for the knot $5_2$ relative to the segment $a=4$.}
\label{fig:states-Trx-Trw-only}
\end{figure}

\begin{example}\label{ex:poset-Trx}
The poset $Tr(x)$ for the segment $a=4$ in our running example, together with the sets $\chi_a(\sigma)$ is in Figure~\ref{fig:states-Trx-Trw-only} (first entries in the inosculation pairs of (co-) rooted trees). 
\end{example}

\begin{figure}
\centering
\includegraphics[scale=.85]{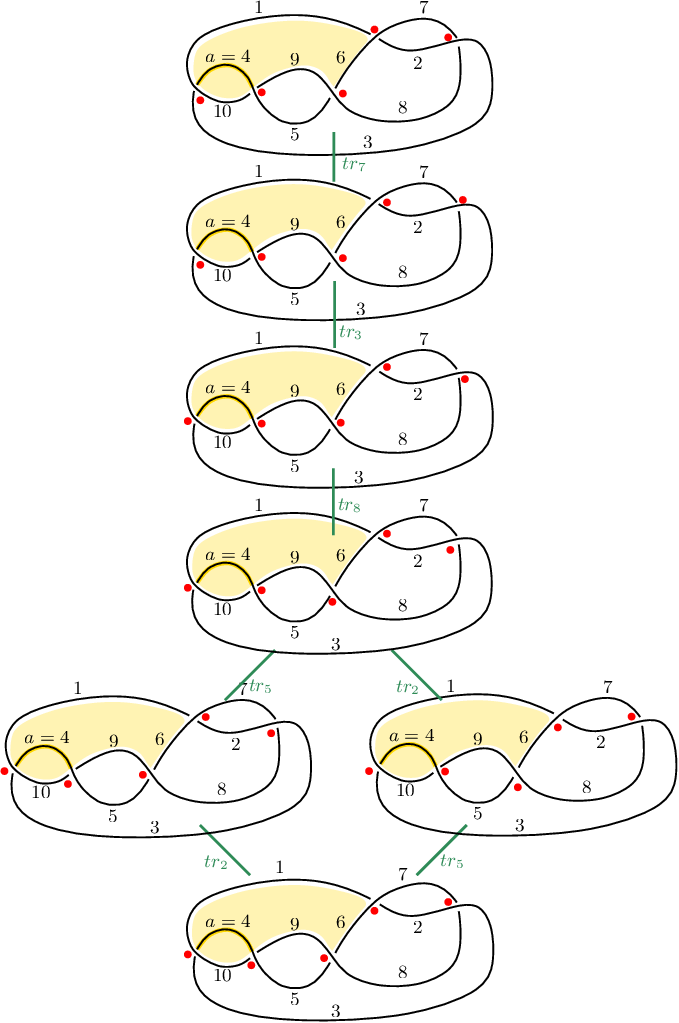}
\caption{The poset of the Kauffman-Alexander states for the knot $5_2$ relative to the segment $a=4$, cf.~Figure~\ref{fig:states-Trx-Trw-only}.}
\label{fig:S9-states}
\end{figure}


Dually to Lemma~\ref{lem Trx 1}, we have the following.
\begin{lemma}\label{lm:Trw-1} Let $\overline{C}\in \overline{Tr}(w)$. Then every vertex different from $w$ has exactly one outgoing arrow in $\overline{C}$. 
\end{lemma}
With this, we can define the dual transposition.

\begin{defn}\label{def:dual-Crowell-t}
Let $\overline{C}\in \overline{Tr}(w)$ and let 
$v\ne w$ be a vertex of $\overline{C}$, with $\alpha$ the unique arrow of $\overline{C}$ starting in $v$. Denote by $\alpha': v\to u$ the unique other arrow starting at $v$ in $\vec D$. If $u$ is not a predecessor of $v$ in $\overline{C}$ then the \emph{(dual) transposition at $v$} 
\[\overline{\tau}_v : \overline{Tr}(w)\longrightarrow \overline{Tr}(w)\] 
is the map that sends $\overline{C}$ to $\overline{\tau}_v \overline{C}:=(\overline{C}\setminus \{\alpha\})\cup \{\alpha'\}$. 
\end{defn}

\begin{figure}
\includegraphics[scale=.6]{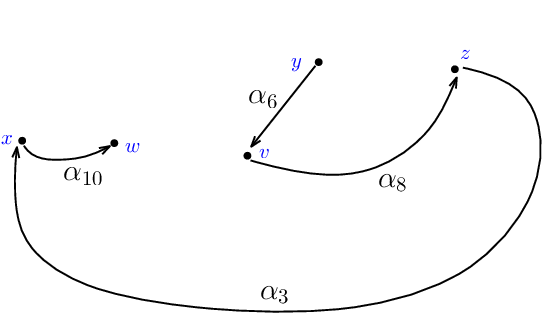}
\caption{The tree 
$\overline{Tr}(w)$ for $\sigma$ and $a$ as in Example~\ref{ex:Crowell-tree-w}.}
\label{fig:Crowell-tree-w}
\end{figure}

\begin{example}\label{ex:Crowell-tree-w}
We continue with the Examples~\ref{ex:crowell-trees} and \ref{ex:crowell-tree-x}, following the chosen $\sigma$ with the opposite orientation. 
Then $\sigma_a^-$ is the cycle formed by going backwards along the arrows 
\[
\alpha_{10},\alpha_3,\alpha_8,\alpha_5,\alpha_9,\alpha_6,\alpha_2,\alpha_7,\alpha_{1},\alpha_4
\]
in that order (starting and ending with $w$). 
We obtain $\overline{\chi_a}(\sigma)=\{\alpha_6,\alpha_8,\alpha_3,\alpha_{10}\}$, so the image is the tree in Figure~\ref{fig:Crowell-tree-w} which is corooted at $w$. 
\end{example}

\begin{example}\label{ex:poset-Trw}
The poset $\overline{Tr}(w)$ for the segment $a=4$ in our running example (with the sets $\overline{\chi_a}(\sigma)$) is shown in Figure~\ref{fig:states-Trx-Trw-only} as the 
second entries in the inosculation pairs of (co-) rooted trees.
\end{example}

\begin{defn} Let $\sigma$ be connected Kauffman-Jones state, and $a:w\to x$ an arrow in $\vec D$. 
 The pair  \[(\chi_a(\sigma),\overline\chi_a(\sigma))\in Tr(x)\times \overline{Tr}(w)\] is called the \emph{inosculation pair} determined by $\sigma$ and $a$.
\end{defn}

Let $\prod_a$ denote the set of all inosculation pairs relative to the segment $a$. 
 
\begin{defn}\label{def inosculation poset}
We define a covering relation on the set of inosculation pairs $\prod_a$ by \[(C_1,\overline C_{\cris 1})\lessdot (C_2,\overline C_2)\] if there is a pair of vertices $u,\overline u$ such that 
\begin{enumerate}\item $C_2=\tau_u C_1$ and $\overline C_2=\overline\tau_{\overline u} \overline C_1$,
\item the unique path in $C_2$ from $x$ to $u$ is larger than the unique path in $C_1$ from $x$ to $u$, and 
\item the unique path in $\overline C_2$ from $\overline u$ to $w$ is larger than the unique path in $\overline C_1$ from $\overline u$ to $w$.
\end{enumerate}
 
We then define a partial order on $\prod_a$ by $(C_1,\overline C_{\cris 1})< (C_2,\overline C_2)$ if there is a sequence of covering relations from $(C_1,\overline C_{\cris 1})$ to $ (C_2,\overline C_2)$.
\end{defn}
See Figure~\ref{fig:states-Trx-Trw-only} for an example of the poset structure of $\prod_a$.

\begin{defn}  We define a poset structure on the set of oriented rooted spanning trees $Tr(x)$ via the bijection $$Tr(x) \longleftrightarrow \prod_a$$ given by $\chi_a(\sigma) \longrightarrow (\chi_a(\sigma),\overline\chi_a(\sigma))$. 
\end{defn}

%
\subsection{Poset isomorphism}\label{sec:poset-iso}
We have the following diagram 
\[
\xymatrix@C45pt{\mathcal{A}_a^D\ar[r]^{\varphi_a}
&J^{D,c}\ar[r]^{(\chi_a,\overline \chi_a)} & \prod_a
}
\]
where the first map $\varphi_a$ is the bijection between Kauffman-Alexander states relative to $a$ and connected Kauffman-Jones states of Theorem~\ref{thm:bijection} and the second map $(\chi_a,\overline \chi_a)$ is the bijection between connected Kauffman-Jones states and inosculation pairs relative to $a$. The main result of this subsection states that the composition of these maps is a poset isomorphism.

\begin{thm} \label{thm iso posets} Let $D$ be an alternating prime link diagram and $x$ a crossing point in $D$. Let $a$ be a segment that is an underpass at $x$. 
Then the composition $(\chi_a,\overline \chi_a)\circ\varphi_a$  is a poset isomorphism from the poset of Kauffman-Alexander states relative to $a$ to the poset of inosculation pairs $\prod_a$ relative to $a$.
 
 In particular,  the poset $\prod_a$ is a distributive lattice.
\end{thm}

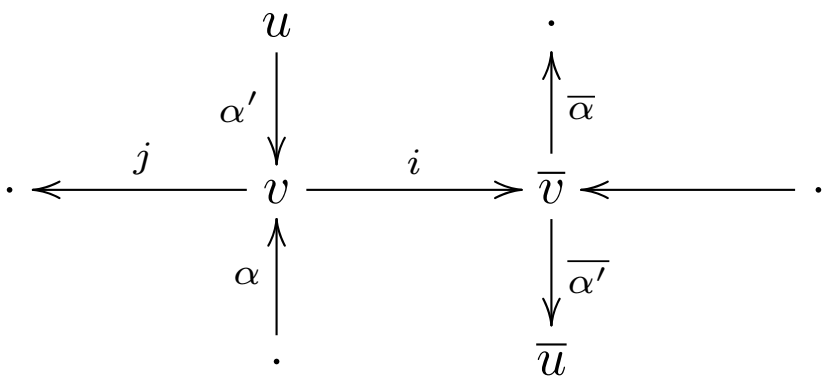
\begin{figure}
\begin{center}
\[\xymatrix@R20pt@C40pt{&u\ar[d]_{\alpha'}  &\cdot\\
 \cdot &v\ar[l]_j \ar[r]^i &\overline v\ar[u]_{\overline \alpha}\ar[d]^{\overline{\alpha'}}&\cdot \ar[l]\\
 &\cdot\ar[u]^\alpha & \overline u 
}
\]
\end{center}
\caption{Proof of Lemma~\ref{lem 113}}\label{Fig 113}
\end{figure}

Figures~\ref{fig:states-Trx-Trw-only} and~\ref{fig:S9-states} illustrates this by showing the two posets.
For the proof of this result, we need the following two lemmas.
\begin{lemma}\label{lem 113}
Let $(C,\overline{C})$ be the inosculation  pair associated to $\sigma=\varphi_{a}(\cS)$. Let $i:v\to \overline{v}$ be an arrow of $\vec D$ such that the underlying segment of $i$ is different from $a$,
and $i$ is not an arrow in $C\cup\overline{C}$. 
Then $\tau_v C$ and $\overline{\tau}_{\overline{v}} \overline{C}$ are both defined.
\end{lemma}
\begin{proof}
By Lemma~\ref{lem Trx 1}, there exists a unique arrow $\alpha\in C$ with terminal vertex $v$. Let $\alpha':u\to v$ be the unique other arrow in $\vec D$ with terminal vertex $v$. Dually, there exists a unique arrow $\overline{\alpha}\in \overline{C}$ with starting vertex $\overline v$, and let $\overline{\alpha'}:\overline v\to \overline u$ be the unique other arrow in $\vec D$ starting at $\overline v$ (Lemma~\ref{lm:Trw-1}). See Figure~\ref{Fig 113} for an illustration.
 
To show that $\tau_v C$ is defined, it suffices to show that $u$ is not a successor of $v$ in $C$. Assume the contrary. Then there exists a path $p:v\leadsto u$ in $C$, and, since $i$ is not in $C$, this path must start with the unique arrow $j \ne i$ that starts at $v$. The assumption that $\alpha\in C$, and that $C$ is obtained by following the oriented path $\sigma_a^+$ given by the Kauffman-Jones state $\sigma$ implies the following two facts. First, the smoothing of $\sigma$ at the crossing point $v$ joins the segments $\alpha$ and $j$, and second, the path $p$ is a subsequence of the arrows along $\sigma_a^+$ between the starting point $v$ and the first occurrence of the point $u$. 
Also, the smoothing of $\sigma$ at $v$ joins the two segments $\alpha'$ and $i$. In particular, the oriented path  $\vec\sigma$ reaches the point $v$ twice before reaching the arrow $i:v\to \overline v.$ Therefore the arrow $i$ is in $\overline {C}$, because it is the first time the reverse path on $\sigma$ reaches the point $v$. This contradicts the assumption that $i \notin \overline{C}$. 
 
Thus $\tau_v C$ is defined. The proof that $\overline{\tau}_{\overline{v}} \overline{C}$ is defined is dual.
\end{proof}

\smallskip
For the second lemma, we 
want to study the effect of a Kauffman transposition at $i$ to the local configuration of a connected Kauffman-Jones state.

\begin{figure}
 \begin{center}
 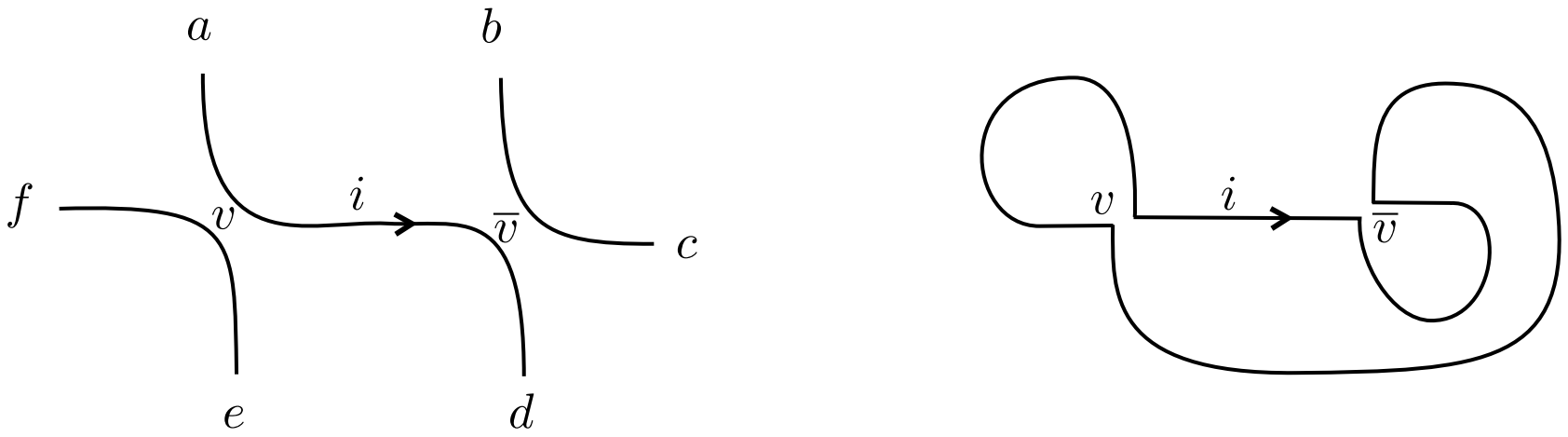
\end{center}
\caption{The left picture shows the part of the connected Kauffman-Jones state $\sigma$ in a neighborhood of the arrow $i:v\to\overline v$. The picture on the right shows all of $\sigma$ in the case (1).}
\label{fig local sigma}
\end{figure}

Consider the local configuration of the connected Kauffman-Jones state $\sigma=\varphi_a(\cS)$ at the arrow $i:v\to\overline v$ illustrated in the left picture in  Figure~\ref{fig local sigma}. This picture shows   $\sigma$ in a neighborhood of the two points $v,\overline v$. We will show that there are exactly two ways to connect the ends $a,b,c,d,e,f$ so that the result is connected and without crossings. These two possibilities are
\begin{enumerate}
 \item $(a,f), (b,e), (c,d)$ and
 \item $(a,b), (c,f),( d,e)$.
\end{enumerate}
Indeed, if $(a,f)$ is a connection, then connecting $(b,c),(d,e)$ produces two circles, and connecting $(b,d),(c,e)$ produces a crossing. 
Similarly,  if $(a,b)$ is a connection, then connecting $(c,d),(e,f)$ produces two circles, and connecting $(c,e),(d,f)$ produces a crossing. 

To cover the remaining case, assume that $a$ is not connected to $b$ or $f$. The connection $(a,c)$ will produce a crossing with each of the possible pairs involving $b$.  Similarly, the connection $(a,e)$ will produce a crossing with pairs involving $f$. Finally, the connection $(a,d)$ would result in three circles $(a,d),(b,c), $ and $(e,f)$. 

This shows that we must be in case (1) or (2). Suppose we are in case (1), which is illustrated in the right hand picture in Figure~\ref{fig local sigma}. Recall that $\sigma =\varphi_a(\cS)$ is the image of a Kauffman-Alexander state $\cS$ under the bijection of Theorem~\ref{thm:bijection}. Now assume there is a state $\sigma'=\varphi_a(\cS')$, where $\cS'$ is obtained from $\cS$ by the Kauffman transposition at the segment $i$. Then $\sigma'$ is obtained from $\sigma$ by changing the smoothing at $v$ and $\overline v$. From the figure it is clear that $\sigma'$ will consist of three circles, one at each vertex $v, \overline v$ and one containing $i$ that surrounds the circle at $\overline v$. This is a contradiction, because Theorem~\ref{thm:bijection} implies that $\sigma'$ is also connected. 

\begin{figure}
 \begin{center}
 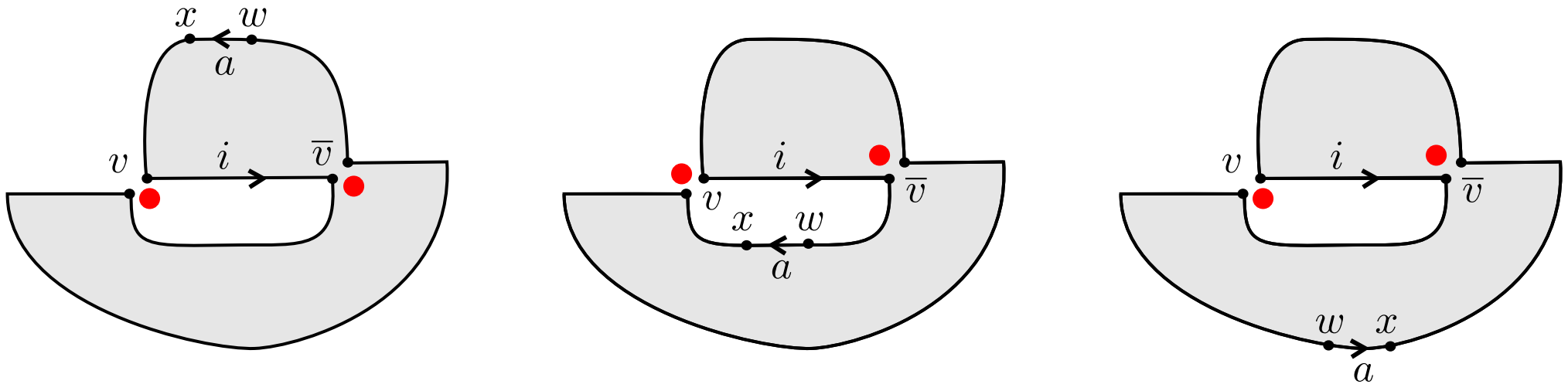
\end{center}
\caption{Three pictures of the oriented path $\sigma_a^+$ in case (2), depending on the position of the arrow $\alpha:w\to x$.}
\label{fig sigma2}
\end{figure}

Therefore, only case (2) is possible which is illustrated in Figure~\ref{fig sigma2}. The figure shows three copies of the state $\sigma$, each considering a different position of the segment $a:w\to x$ relative to $v$ and $\overline v$ along the oriented path $\sigma_a^+$. Recall that $\sigma_a^+$ starts and ends at $x$, and the reverse path $\sigma_a^-$ starts and ends at $w$. In the first two pictures, the path $\sigma_a^+$ reaches $v$ before reaching $\overline v$ and in the third picture it reaches $\overline v$ before $v$. The latter situation only has one picture because $v$ and $\overline v$ are connected by a single arrow. The figure also shows a checkerboard coloring in grey and Kauffman-Alexander state markers as red dots.

Let us first explain the position of  the state markers. Our construction of the bijection $\varphi_a$ in Theorem~\ref{thm:bijection} implies that the state marker at a crossing point lies in a shaded region if and only if the smoothing at that point    joins the two shaded regions. Moreover, in this case, the state marker lies in the shaded region that is further away (in the spanning tree of the Tait graph) from the shaded region at the segment $a$. This explains the position of the   state markers at the crossing point $\overline v$. Similarly, if two unshaded regions are joined, then the state marker lies in the unshaded region that is further away from the unshaded region at the segment $a$.  This explains the position of the markers at the crossing point $v$. In the first picture in Figure~\ref{fig sigma2}, only the marker at $v$ is adjacent to the segment $i$, and in the second picture only the marker at $\overline v$ is. This means that for these Kauffman-Alexander states, the transposition at the segment $i$ is not defined. On the other hand, in the situation of the third picture, both markers are at $i$ and the transposition is defined. 

Now let us consider the situation for the transposition $(\tau_v,\overline\tau_{\overline v})$ of the inosculation pair $(C,\overline C)$ determined by $\sigma$.
In the situation shown in the left picture in the figure,  the path $\sigma_a^+$ reaches the vertex $\overline v$ for the first time via the arrow $i$, and therefore the arrow $i$ is in the tree $C$. In the situation in the central picture, 
 the reverse path $\sigma_a^-$ reaches the vertex $v$ for the first time via the (opposite of the) arrow $i$, and therefore the arrow $i$ is in $\overline C$.  This shows that if the path $\sigma_a^+$ reaches $v$ before reaching $\overline v$ then one of the transpositions $\tau_v$ or $\overline\tau_{\overline v}$ is not defined. 

On the other hand, in the situation of the third picture,    the path $\sigma_a^+$ reaches the vertex $\overline v$  for the first time via an arrow that is different from $i$ and so $i$ is not in $C$. Dually, the reverse path $\sigma_a^-$ reaches the vertex $v$ for the first time via an arrow that is different from $i$ and hence $i$ is not in $\overline{C}$. This shows that  both transpositions $\tau_v, \overline\tau_{\overline v}$ are defined.

We summarize the above discussion as follows.
\begin{lemma}\label{lem 114}
Assume the Kauffman-Alexander transposition at the segment $i:v\to \overline v$ transforms the state $\cS$ into the  state $\cS'$, and let $\sigma=\varphi_a(\cS)$,  $\sigma'=\varphi_a(\cS')$ the corresponding connected Kauffman-Jones states. Furthermore, let $C$ be the oriented spanning tree of $\vec D$ rooted at $x$ and $\overline C$ the oriented spanning tree of $\vec D$ corooted at $w$ determined by $\sigma$ via the bijection 
  $(\chi_a,\overline \chi_a)$. 
 Then 
 \smallskip
 
\noindent{\rm(a)} $\sigma $ is of the form shown in the rightmost picture in Figure \ref{fig sigma2}.
\smallskip

\noindent{\rm(b)} The transposition  $(\tau_v C, \overline{\tau}_{\overline v}\overline C)$ of the inosculation pair $(C,\overline C)$ is defined. 
\smallskip

\noindent{\rm(c)} The bijection $(\chi_a,\overline \chi_a)$ 
maps $\sigma'$ to 
 $(\tau_v C,\overline \tau_{\overline v} \overline{C})$.
\end{lemma}

\medskip 


{\it  Proof of Theorem~\ref{thm iso posets}.} 
We have seen in Theorem~\ref{thm min tree} that the minimal Kauffman-Alexander state $\cS$ is mapped by $\varphi_a$ to the Kauffman-Jones state that corresponds to the spanning tree of the Tait graph that is obtained by counterclockwise depth first search relative to the segment $a$. 
It follows from the construction of 
$(\chi_a,\overline \chi_a)$   
that  
the composition $(\chi_a,\overline \chi_a)\circ\varphi_a(\cS)$ is the inosculation pair in $\prod_a$ 
obtained by counterclockwise depth first search in $\vec D$ relative to the arrow $a$. From the  definition of the order relation on inosculation pairs, we see that $(\chi_a,\overline \chi_a)\circ\varphi_a(\cS)$
is the minimal element in $\prod_a$ because every transposition $(\tau_v,\overline \tau_{\overline v})$
will produce an element that is larger.

Dually, the maximal Kauffman-Alexander state is mapped to the maximal element of 
$\prod_a$ 
given by clockwise depth first search in $\vec D$ relative to the arrow $a$.  
 
Furthermore, Lemma \ref{lem 114} shows that our map  $(\chi_a,\overline\chi_a)\circ\varphi_a$
preserves the covering relations in the two posets. This completes the proof that the poset of Kauffman-Alexander states is isomorphic to 
 the poset of inosculations pairs $\prod_a$ and, hence, to the poset of 
oriented rooted spanning trees $Tr(x)$ and to the poset of oriented corooted spanning trees $\overline{Tr}(w)$. 

Finally the poset of Kauffman-Alexander states of a prime link is a distributive lattice \cite{GL86}. Therefore the posets $\prod_a, Tr(x)$, and $\overline{Tr}(w)$ are so, too. \qed.

\begin{remark}
The join irreducible elements of the distributive lattice of Kauffman-Alexander states and their poset structure were described in \cite{BMS3}.
\end{remark}
%
\section{The Tait graph model extends Crowell's model for non-alternating links}\label{sec: posetstruct}

%
\subsection{Weighted poset isomorphism: The Tait graph model versus Crowell's model}\label{sec:tait-vs-crowell}
Let us start with the poset isomorphisms
\[\xymatrix@C45pt{\mathcal{A}_a^D\ar[r]^{\varphi_a}
&J^{D,c}\ar[r]^{(\chi_a,\overline \chi_a)} & \prod_a
}\]
where the first map $\varphi_a$ is the bijection between Kauffman-Alexander states relative to $a$ and connected Kauffman-Jones states of Theorem~\ref{thm:bijection} and the second map $(\chi_a,\overline \chi_a)$ is the bijection between connected Kauffman-Jones states and inosculation pairs relative to $a$ from Section~\ref{sec:poset-iso}.

\begin{lemma} \label{cor iso posets} For any alternating link diagram the composition $\chi_a\circ\varphi_a$  is a poset isomorphism from the poset of Kauffman-Alexander states relative to $a$ to the poset of Crowell trees:
\[\xymatrix@C45pt{\mathcal{A}_a^D\ar[r]^{\chi_a \circ \varphi_a}_{\cong} & Tr(x)
}\]
In particular, if $D$ is prime, then the covering relation that we defined on the set of Crowell trees forms a distributive lattice.
 \end{lemma} 
 \begin{proof}
     This result follows from Theorem \ref{thm iso posets} and the definition of the poset structure on $Tr(x)$.
 \end{proof}
 
So far this result shows that the composition of these maps is a poset isomorphism. In the following part we study the weight structures on these posets and we will show that the correspondences preserve the weight structures as well, as follows.

We recall that the poset of Kauffman-Alexander states comes with the Kauffman weight: $(\cA_a^D, w_K)$ (as in Theorem \ref{thm kw}) and the poset structure that we defined on the set of Crowell trees comes with the Crowell weight $(Tr(x),w_C)$ (as in Definition \ref{defn cw}). We will show that these structures are compatible one with the other.

\begin{thm}\label{thm identif weight a}
For any prime alternating link diagram, the weighted poset of Kauffman-Alexander states with the Kauffman weights is isomorphic with the weighted poset of spanning trees of Crowell graph with Crowell's weight:
\begin{equation}
\xymatrix@C45pt{(\cA_a^D, w_K)\ar[r]^{\chi_a \circ \varphi_a}_{\cong} & (Tr(x),w_C).
}
\end{equation}
\end{thm}
\begin{proof}
Following Lemma \ref{lem 114}, we know that the minimal Kauffman-Alexander state is mapped to the minimal Crowell state. Let us fix a Kauffman-Alexander transposition at a segment $i:v\to \overline v$ that transforms the state $\cS$ into the  state $\cS'$. Let us suppose that $i$ goes from an overcrossing to an undercrossing, corresponding to the  Figure \ref{Fig 113}. Let $\sigma=\varphi_a(\cS)$, $\sigma'=\varphi_a(\cS')$ the corresponding connected Kauffman-Jones states. Furthermore, let $C=\chi_a(\sigma)$ be the oriented spanning tree of $\vec D$ rooted at $x$ and $\overline C$ the oriented spanning tree of $\vec D$ co-rooted at $w$ determined by $\sigma$ via the bijection $\chi_a$. 
We have proved that $\sigma $ has to be of the form shown in the rightmost picture in Figure \ref{fig sigma2}. Moreover:
$$\chi_a(\sigma')=\tau_v C$$
Therefore it is enough to prove that:
\begin{equation}\label{weightcond}
     \frac{w_K(\cS')}{w_K(\cS)}=\frac{w_C(\tau_v (C)}{w_C(C))}.
 \end{equation}

Following Kauffman's definition, we have a counterclockwise transposition, so 
\begin{equation}
w_K(\cS')=-t^{-1} \ w_K(\cS).
\end{equation}
Now, looking at the picture \ref{Fig 113}, we see that from $C$ to $C'$ we replace $\alpha$ (which had a local Crowell weight contribution $-t$) by $\alpha'$ (which has a local Crowell weight contribution $1$), which means that we have:
 \begin{equation}
w_C(\tau_v (C))=-t^{-1} \ w_C(C). 
\end{equation}
    Putting together the previous two relations we conclude that the weight relation \ref{weightcond} holds. 
    
    An analog argument shows that this weight relation holds also for the case where $i$ goes from an overcrossing to an undercrossing. We conclude that the isomorphism preserves the weights of the lattices.
\end{proof}

Combining this theorem with Theorem~\ref{thm kw alt}, we obtain the following result.
\begin{thm}\label{thm identifweight}
For any prime link diagram, the weighted poset of spanning trees of the Tait graph with the angle weights is isomorphic with the weighted poset of spanning trees of Crowell graph with the Crowell's weight: 
\begin{equation}
\xymatrix@C75pt{  (St(G),  w_{a,\mathbb{Z}}) \ar[r]^{\psi_a^{-1} \circ \chi_a \circ \varphi_a }_{\cong}&
 (Tr(x),w_C)} 
\end{equation}
\end{thm}
\qed

%
\subsection{Weighted poset isomorphism: The Tait graph model extends Crowell's model to general links} 

Theorem~\ref{thm identifweight} 
combined with our Tait graph model for the Alexander polynomial from Theorem~\ref{thm:alexander-poly}) now yields the following result.

\begin{corollary}\label{thm:alexander-poly-altern'} 
Let $L$ be an oriented alternating link with diagram $D$. For every segment $a$ of $D$, 
 the isomorphism of Theorem~\ref{thm identifweight} induces a term-wise correspondence 
\[\Delta_L(t)=\sum_{H \in St(G)} (-t)^{w_{a,\mathbb{Z}}(H)} \quad \longleftrightarrow \quad\Delta_L(t)=\sum_{T\in Tr(x)} w_C(T)
\]
where the first sum is over all spanning trees $H$ of the Tait graph $G$  and the second sum is over all oriented rooted spanning trees of the Crowell graph $\vec D$.
\end{corollary}
As we discussed in the definition of Crowell's model, its combinatorics uses in an essential manner the property of an alternating diagram in order to have the Crowell oriented graph. This method doesn't produce a well-defined oriented graph if $D$ is non-alternating. In our case, for alternating diagrams we defined the angle weights and showed that they encode precisely the coefficients of the Alexander polynomial as the ones from Crowell's model. 

We then extended this model to non-alternating diagrams, for which we constructed the twisted angle weights, and showed that they encode the coefficients of the Alexander polynomial for general link cases. These weights are purely combinatorial, but their definition has as origin in cluster algebras, via the $F-$polynomial.

We end by concluding that our twisted model from Theorem \ref{thm:alexander-poly} provides a generalisation of Crowell's model for general links. 
\begin{remark}\label{thm:alexander-poly'}
Let $L$ be an oriented prime link with diagram $D$. Then the combinatorial model for the Alexander polynomial via the twisted angle weights provides an extension of Crowell's model for general link cases:
\[\Delta_L(t)=\sum_{H \in St(G)} (-1)^{l(H)} (-t)^{w_{a,\mathbb{Z}}(H)}
\]
where the sum is over all spanning trees $H$ of the Tait graph.
\end{remark}

%
\section{The Jones polynomial from spanning subgraphs of the Tait graph}\label{sec jones}

 We see that the Alexander polynomial arises from angle weights on trees on the Tait graph. 
In this section, we show that the Jones polynomial can also be realised in terms of the Tait graph. More precisely, we give a formula for the Jones polynomial as a weighted sum over the spanning subgraphs of the Tait graph via ``edge weights''.
\subsection{Edge weight function on the Tait graph}
We now introduce a weight on the \emph{edges} of the Tait graph. These edge weights are either $+1$ or $-1$. 
\begin{defn}
Let $D$ be a link diagram with Tait graph $G$ whose vertices are the shaded regions. Let $x$ be a crossing point in $D$ (hence $x$ is an edge in $G$). The \emph{edge weight} $\varpi(x)$ of $x$ in $G$ is defined as 
\[ \varpi(x)=\left\{\begin{array}{ll} +1 &\textup{if the positive smoothing of the crossing point $x$ in $D$ joins two shaded regions};\\ -1&\textup{otherwise.} 
\end{array}\right.\]
The \emph{edge weight of a subgraph} $H$ of $G$ is defined as the sum of its edge weights
\[\varpi(H)=\sum_{x\in H} \varpi(x).\]
\end{defn}

\begin{figure}
\includegraphics[scale=.9]{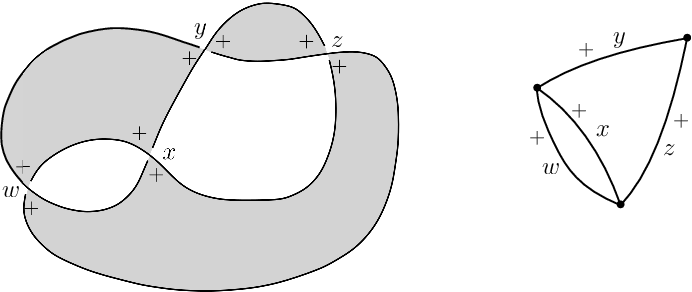}
\caption{Edge weights for the figure eight knot  and its Tait graph.
}
\label{fig:edge-wt-fig8}
\end{figure}

\begin{example}\label{ex:edge-weights}
Figure~\ref{fig:edge-wt-fig8} shows the edge weights on a diagram of the figure eight knot $4_1$ and on its Tait graph. In this example all edge weights are $+1$. 
In Example~\ref{ex:jones-graphs} we list the $\varphi(H)$ for subgraphs $H$ of $G$.
\end{example}

%
\subsection{The Jones polynomial of a link via edge weights on the Tait graph}

\begin{prop}
Let $L$ be a link with diagram $D$ and let $G=(V(G),E(G))$ be the Tait graph of $D$. 
Then the Kauffman-Jones states are in bijection with subsets of the set of edges of $G$:
\[
J^D \quad \longleftrightarrow 
\quad \cP(E(G)).
\]
\end{prop}
\begin{proof}
A Kauffman-Jones state is given by the choice of a smoothing at every crossing point $x$ of the diagram. The corresponding subset of $E(G)$ contains the edge $x$ precisely if  the smoothing connects two shaded regions, as in type (ii) in Figure~\ref{fig:markers}. Conversely, a set of edges $E$ of $G$ defines a unique Kauffman-Jones state by joining the shaded regions at a crossing point $x$ if and only if the edge $x$ is in the subset $E$. These two maps are clearly inverse to each other.
\end{proof}

The following corollary is immediate.
Recall that a \emph{spanning subgraph} of $G$ is a subgraph that contains all vertices of $G$.

\begin{corollary}\label{cor Jones} The Kauffman-Jones states are in bijection with spanning subgraphs of $G$:
\[
J^D 
\quad \longleftrightarrow 
\quad 
\left\{ 
\mbox{spanning subgraphs of $G$}
\right\} 
\]
\end{corollary}
\begin{proof}
In view of the proposition, it suffices to note that the mapping $E\mapsto (V(G),E)$  is a bijection from $\cP(E(G))$ to the set of spanning subgraphs of $G$.
\end{proof}

To state our next result, we introduce the following notation. Let $H$ be a spanning subgraph of $G$. Let $k(H):=\rk\, \pi_0(H) + \rk\,\pi_1(H)-1$. 
Note that $\rk\, \pi_0(H)$ is the number of connected components of $H$ and $\rk\,\pi_1(H)$ is the number of chordless cycles in $H$. 

Recall that we write ${\rm sp}(G)$ for the set of 
spanning subgraphs of $G$.

\begin{thm}\label{thm:jones-poly}
Let $L$ be a link with diagram $D$. 

\begin{enumerate}\item[{\rm (1)}] The bracket polynomial of $D$ is equal to \[
 \left< D \right> = 
A^{-\varpi(G)}
\sum_{ H\in{\rm sp}( G)} A^{2\varpi(H)} (-A^2-A^{-2})^{k(H)}
\]
\item[{\rm (2)}] The Jones polynomial of $L$ is equal to 
\[
 J_L(t)= 
(-1)^{\textup{Wr}(D)} \,t^{(\varpi(G) +3 \textup{Wr}(D))/4}
\sum_{ H\in{\rm sp}( G)}  t^{-\varpi(H)/2} (-t^{-1/2}-t^{1/2})^{k(H)}.
\]
\end{enumerate}
Here $\textup{Wr}(D)$ is the writhe of the diagram, given by the difference between the number of positive crossings and negative crossings.
\end{thm}
\begin{proof}

The bracket polynomial is defined as 

\[\langle D\rangle=\sum_{\sigma\in J^D}
A^{\sigma^+-\sigma^-} (-A^2-A^{-2})^{|\sigma|-1},\] 
where the sum is over all  Kauffman-Jones states $\sigma$, the symbols $\sigma^+$ and $\sigma^-$ denote the number of positive and negative smoothings in $\sigma$, respectively, 
and $|\sigma|$ is the number of connected components of $\sigma$ (see Definition~\ref{def:bracket}). Under the bijection $\sigma\mapsto H(\sigma)$ in Corollary~\ref{cor Jones}, the subgraph $H(\sigma)$ of $G$ contains
the edge $x$ if and only if the smoothing at $x$ connects two shaded regions. 
Moreover the weight $\varpi(x)$ of this edge is 1 if the smoothing is positive and -1 if the smoothing is negative. 
Thus  $\sigma^+-\sigma^-=\varpi(H)-(\varpi(G)-\varpi(H))=-\varpi(G)+2\varpi(H)$. 

On the other hand, since every smoothing connects either two shaded regions or two white regions, then every connected component of $\sigma $ corresponds to a cycle in  the Tait graph, or in the dual Tait graph. Thus the number $|\sigma|$ of connected components is equal to the  number of chordless cycles in $H$ plus the number of chordless cycles in the complement $\overline{H}$ of $H$ in $G$. Now the number of chordless cycles in $H$ is equal to the $\textup{rk}\,\pi_1(H)$, and the number of chordless cycles in $\overline{H}$ is equal to the number of connected components of $H$, and this  is equal to  the rank of $\pi_0(H)$. Hence $|\sigma|-1= \textup{rk}\,\pi_0(H) + \textup{rk}\,\pi_1(H)-1=k(h)$. This completes the proof of (1). Formula (2) follows from (1) by the usual transformation from the bracket polynomial to the Jones polynomial, given by   
multiplication by $(-A)^{-3 Wr (D)}$ and the substitution $t=A^{-1/4}$.
\end{proof}
\begin{example}\label{ex:jones-graphs}
We compute the Jones polynomial of the figure eight knot $4_1$, using the edge weights determined in Example~\ref{ex:edge-weights}. The Tait graph $G$ has $4$ edges, so we have to consider $16$ spanning subgraphs. We list them by the edges contained in the subgraph, omitting the commas to save space (we do not list the vertices as every spanning subgraph contains all vertices of $G$). We write $E(H)$ to denote the edges of $H$.

\[
\begin{array}{l|rrrrrrrrrrrrrrrr}
E(H) & \emptyset & w & x & y & z & wx & wy & wz & 
xy & xz & yz & wxy & wxz & wyz & xyz & wxyz\\ \hline 
\varpi(H) & 0 & 1 & 1 & 1 & 1 & 2 & 2 & 2 & 2 & 2 & 2 & 3 & 3 & 3 & 3 & 4\\ 
\varpi(\overline{H}) & 4 & 3 & 3 & 3 & 3 & 2 & 2 & 2 & 2 & 2 & 2 & 1 & 1 & 1 & 1 & 0\\ 
\rk\pi_0(H) & 3 & 2 & 2 & 2 & 2 & 2 & 1 & 1 & 1 & 1 & 1 & 1 & 1 & 1 & 1 & 1\\ 
\rk\pi_1(H) & 0 & 0 & 0 & 0 & 0 & 1 & 0 & 0 & 0 & 0 & 0 & 1 & 1 & 1 & 1 & 2 \\ 
k(H) & 2 & 1 & 1 & 1 & 1 & 2 & 0 & 0 & 0 & 0 & 0 & 1 & 1 & 1 & 1 & 2\\
\end{array}
\]
We thus obtain the Jones polynomial using the formula from Theorem~\ref{thm:jones-poly} (writing $\delta$ for $-A^2-A^{-2})$ 
\[
\langle 4_1 \rangle =A^{-4}\left( 
A^0\delta^2 + 4 A^{2\cdot 1}\delta^1 + 
A^{2\cdot 2}\delta^2 + 5 A^{2\cdot 2}\delta^0 + 4A^{2\cdot 3}\delta^1 + A^{2\cdot 4}\delta^2
\right) = 
A^{-4}(A^{-4}-1+A^4 - A^8 + A^{12})
\]
Setting $A=t^{-\frac{1}{4}}$, 
and using the fact that $wr(4_1)=0$, 
we obtain 
\[
J(4_1)=t^2-t^1+1-t^{-1}+t^{-2}
,\]
as desired.
\end{example}

\begin{example}
Taking the unknot instead, with the diagram from Figure~\ref{fig:weight-alex-unknot}, the table with the spanning subgraphs becomes 
the following (noting that $\rk\pi_0(H),\ \rk\pi_1(H)$ and $k(H)$ remain the same). 
\[
\begin{array}{l|rrrrrrrrrrrrrrrr}
E(H) & \emptyset & w & x & y & z & wx & wy & wz & 
xy & xz & yz & wxy & wxz & wyz & xyz & wxyz\\ \hline 
\varpi(H) & 0 & -1 & 1 & 1 & 1 & 0 & 0 & 0 & 2 & 2 & 2 & 1 & 1 & 1 & 3 & 2\\ 
\varpi(\overline{H}) & 2 & 3 & 1 & 1 & 1 & 2 & 2 & 2 & 0 & 0 & 0 & 1 & 1 & 1 & -1 & 0 
\end{array}
\]
We obtain \\$\langle D\rangle=
A^{-2}
\left( 
A^0\delta^2 
+A^{-2}\delta^1
+ 3 A^{2\cdot 1}\delta^1 
+  A^{0}\delta^2 
+2A^0\delta^0+ 3 A^{2\cdot 2}\delta^0 + 3A^{2\cdot 1}\delta^1 
+A^{2\cdot 3}\delta^1+A^{2\cdot 2}\delta^2
\right)
=A^{-6}$. 
Here, $w(D)=2$, and thus $J=1$, as desired. 
\end{example}

A consequence of Theorem~\ref{thm:jones-poly} is the following: 
\begin{corollary}\label{cor:find-b}
Let $L$ be an alternating link with an alternating diagram $D$  with a checkerboard coloring.
Let $b$ be the integer from the formula  in Theorem~\ref{thm b}. Then we have 
\[
 |b| = 
|\# \mbox{shaded regions of $D$} - \# \mbox{unshaded regions of $D$} |.
\]
\end{corollary}
\begin{proof}
Let $n$ denote the number of crossing points of $D$. Choose a checkerboard coloring of $D$ and let $s$ be the number of shaded regions and $u$ the number of unshaded regions. Then $u+s=n+2$ is the total number of regions. 

By definition, the number $b$ is the power of $A$ for every connected Kauffman-Jones state in the formula for the bracket polynomial in Theorem~\ref{thm b}. In our formula in Theorem~\ref{thm:jones-poly}, the connected states correspond to the graphs $H$ that are spanning trees. The contribution of such an $H$ to the bracket polynomial is $A^{-\varpi(G)+2\varpi(H)}$. So we must show that $|-\varpi(G)+2\varpi(H)|=|s-u|$.

Since $D$ is an alternating diagram, all edges of $G$ have the same edge weight, say $+1$. Thus $\varpi(H)$ is equal to  the number of edges in $H$, which is equal to the number of vertices of $H$ minus 1, because $H$ is a tree. Moreover, since $H$ is a spanning tree, it has the same number of vertices as the Tait graph $G$, which is the number of shaded regions $s$. 
We thus have 
$\varpi(H)=s-1.$

On the other hand, $\varpi(G)$ is the number of edges in $G$, which is equal to the number of crossing points $n$. 
This shows that 
\[|b|=|-\varpi(G)+2\varpi(H)|
=|-n+2(s-1)|.
\]
Now using $u+s=n+2$, we conclude that $b=s-u$.
\end{proof}

\bibliographystyle{alpha}
\bibliography{biblio}

\end{document}